\documentclass[11pt,oneside]{article}
\usepackage[T1]{fontenc}
\usepackage{amsmath,amssymb,amsthm}
\usepackage{mathptmx}
\usepackage[a4paper,left=27mm,right=27mm,top=27mm,bottom=27mm,
  headheight=15pt,headsep=15pt,footskip=27pt]{geometry}
\usepackage{fancyhdr,cite}
\usepackage[bookmarksnumbered,hidelinks,hyperfootnotes=false]{hyperref}
\hypersetup{pdftitle={Uniqueness and stability of steady boundary layers for dilatant power-law fluids},
 pdfauthor={Zhonger Wu},pdfsubject={Open Problem 10 of Oleinik and Samokhin},
 pdfkeywords={boundary layer, dilatant fluid, stability, comparison principle, wall stress}}
\allowdisplaybreaks[2]
\makeatletter
\renewcommand{\section}{\@startsection{section}{1}{0pt}%
 {-3ex plus -.6ex minus -.2ex}{1.45ex plus .2ex}{\normalfont\large\bfseries}}
\renewcommand{\subsection}{\@startsection{subsection}{2}{0pt}%
 {-2.4ex plus -.4ex minus -.2ex}{1.1ex plus .2ex}{\normalfont\normalsize\itshape}}
\renewcommand{\@seccntformat}[1]{\csname the#1\endcsname.\enspace}
\renewcommand\@biblabel[1]{[#1]}
\makeatother
\numberwithin{equation}{section}
\newtheorem{theorem}{Theorem}[section]
\newtheorem{lemma}{Lemma}[section]
\newtheorem{proposition}{Proposition}[section]
\newtheorem{corollary}{Corollary}[section]
\theoremstyle{definition}
\newtheorem{definition}{Definition}[section]
\newtheorem{remark}{Remark}[section]
\newtheorem{example}{Example}[section]
\newcommand{\R}{\mathbb R}
\newcommand{\D}{\mathcal D}
\newcommand{\dd}{\,d}
\newcommand{\dpv}{\partial_\psi}
\newcommand{\dpsi}{\dd\psi}
\newcommand{\dx}{\dd x}
\newcommand{\dy}{\dd y}
\newcommand{\wb}{\overline w}
\newcommand{\pb}{\overline p}
\newcommand{\ub}{\overline u}
\newcommand{\vb}{\overline v}
\newcommand{\eps}{\varepsilon}
\newcommand{\loc}{\mathrm{loc}}
\newcommand{\one}{\mathbf{1}}

\newcommand{\norm}[1]{\left\|#1\right\|}

\newcommand{\doi}[2]{\href{https://doi.org/#1}{#2}}
\newcommand{\arx}[1]{\href{https://arxiv.org/abs/#1}{\mbox{arXiv:#1}}}
\begin{document}
\thispagestyle{plain}
\begin{center}
{\fontsize{17}{20.5}\selectfont\bfseries Uniqueness and stability of steady boundary layers\\for dilatant power-law fluids\par}
\vspace{11pt}
{\large Zhonger Wu\par}
\vspace{5pt}
{\small\itshape Department of Mathematics, Shantou University, Shantou 515063, China\par}
\end{center}
\vspace{5pt}
\noindent\textbf{Abstract}\par
\begingroup\small
Oleinik and Samokhin asked in Open Problem~10 of \emph{Mathematical Models in Boundary Layer Theory} (Chapman \& Hall/CRC, 1999, p.~502) whether weak solutions of the steady boundary layer equations for dilatant fluids are unique without the assumption of finite thickness. We prove uniqueness for every power-law index $n>1$ on the interval of their existence theorem. The pressure gradient may change sign, and the inlet velocity may approach the outer flow at an arbitrary rate. We compare each solution with a reference solution whose tangential velocity has uniformly positive shear and a square-integrable streamwise derivative near the wall. An integrable weight controls the far field. On a common interval of existence, under uniform bounds and a common inlet lower bound, we obtain Lipschitz estimates relative to a fixed reference solution for small perturbations of the data and the power-law parameters. The estimates in weighted $L^2$ for tangential velocity and in $L^1$ for wall stress and wall shear rate are sharp for joint variations of inflow and suction. For nondecreasing outer velocity we prove one-sided and two-sided $L^1$ contraction in von Mises variables. Under the global existence hypotheses we determine the optimal factors for prescribed inlet suprema. Both are attained precisely when the outer velocity is constant up to the section considered.
\par\endgroup
\begingroup\renewcommand{\thefootnote}{}\footnotetext{\textit{E-mail address}\quad
\href{mailto:wze622520@163.com}{wze622520@163.com}.}\endgroup
\section{Introduction}\label{intro}
We consider the steady boundary layer equations for a dilatant fluid in $D_X=\{(x,y)\mid 0<x<X,\ y>0\}$,
\begin{equation}\label{physical}
 \begin{cases}
 u\partial_xu+v\partial_yu-\nu\partial_y\big(|\partial_yu|^{n-1}\partial_yu\big)
     =U\partial_xU,\\
 \partial_xu+\partial_yv=0,
 \end{cases}
\end{equation}
with the initial-boundary conditions
\begin{equation}\label{bc}
 \begin{cases}
 u|_{x=0}=u_0(y),\\
 (u,v)|_{y=0}=(0,v_0(x)),\\
 \displaystyle\lim_{y\to+\infty}u(x,y)=U(x).
 \end{cases}
\end{equation}
Here $(u,v)$ denotes the velocity field, $\nu>0$ is a constant and $n>1$ is the power-law index. The outer flow $U(x)>0$ and the pressure $P(x)$ satisfy Bernoulli's law $U\partial_xU=-\partial_xP$. Since $u_0$ is prescribed at $x=0$, \eqref{physical}--\eqref{bc} is usually called the continuation problem for the steady boundary layer.

The first aim of this paper is to answer \emph{Open Problem~10} proposed by Oleinik and Samokhin in \cite[p.~502]{OS}. To explain this problem, we first recall a special property of the dilatant fluid. Since the coefficient $n|\partial_yu|^{n-1}$ vanishes at $\partial_yu=0$, it may happen that, for some $Y>0$,
\begin{equation}\label{finite}
             u(x,y)\equiv U(x),\qquad 0\le x\le X,\quad y\ge Y.
\end{equation}
In this case the boundary layer has finite thickness. When the velocity defect persists at every height, the comparison must account for the flux at infinity. For the results on the finite propagation of perturbations and the solvability of the corresponding boundary layer equations, we refer to Samokhin \cite{Sam86,Sam87,Sam90} and Antontsev, D\'iaz and Shmarev \cite{ADS}.

In Section~8.4 of \cite{OS}, Oleinik and Samokhin established existence for positive inlet profiles satisfying regularity and compatibility conditions and approaching $U(0)$ at infinity. Their uniqueness argument uses \eqref{finite}. In particular, the uniqueness part of Theorem~8.4.13 in \cite{OS} requires
\begin{equation}\label{extra}
 \partial_xU>0,\qquad v_0\le0,\qquad
 u_0(y)\equiv U(0)\quad\text{for } y\ge Y_0
\end{equation}
for some $Y_0>0$. For the transformed problem, Theorems~8.4.11 and~8.4.12 of \cite{OS} also assume monotonicity of the inlet profile.

Even an exponentially small velocity defect can violate the last condition in \eqref{extra}. Thus the uniqueness theorem leaves open the case of many inlet profiles covered by the existence theorem. In their comments on Chapter~8 and in Open Problem~10, Oleinik and Samokhin \cite[pp.~455, 502]{OS} asked whether uniqueness holds without \eqref{finite}. We prove that it does on the entire interval supplied by their existence theorem. On this interval neither $\partial_xU$ nor $v_0$ is required to have a fixed sign.

When $n=1$, \eqref{physical} reduces to the two-dimensional steady Prandtl equations. For the existence and uniqueness of solutions and the regularity up to the boundary under a favorable pressure gradient, we refer to \cite{OS,WangZhang}. For the unsteady Prandtl equations, Xin and Zhang \cite{XinZhang} obtained the global existence of weak solutions under the monotonicity and favorable pressure assumptions. The uniqueness and continuous dependence of such weak solutions were studied by Xin, Zhang and Zhao \cite{XZZ}. Alexandre et al.\ \cite{Alex} proved local well-posedness for small perturbations of a monotone shear flow. Masmoudi and Wong \cite{MW} obtained local well-posedness in weighted Sobolev spaces for monotone data by energy estimates.

Under a monotonicity assumption, the local well-posedness of the unsteady boundary layer equations for power-law fluids was studied in \cite{WT} for the pseudo-plastic case $1/3<n<1$ and in \cite{ZW} for the dilatant case $n>1$.

For the steady problem \eqref{physical}--\eqref{bc}, the initial velocity need not be monotone and $\partial_yu$ may vanish on a whole interval. Thus a uniqueness argument involving division by $\partial_yu$ cannot be applied directly. We use the positivity of $u$ for $y>0$ to introduce the von Mises variables. For uniqueness we use a positive lower bound of $\partial_yu$ only near the wall and only for one of the solutions.

The wall shear stress determines the tangential force exerted by the fluid on the wall. How does this force change with the inflow, the injection or suction velocity, or the parameters in the power law? Even a uniform estimate of the velocity difference does not control the trace of its normal derivative. For a fixed constitutive law, the sign of the transformed velocity difference near the wall allows us to recover the absolute difference of the wall stresses in a local integral inequality. Separating the contribution of the constitutive law then allows us to treat changes of the power-law index as well.

Unless otherwise specified, we assume $U\in C^1[0,X]$, $U>0$, $v_0\in C[0,X]$, $n>1$ and $\nu>0$. Derivatives of weak solutions are understood in the sense of distributions.

\begin{definition}\label{physicalclass}
A pair of functions $(u,v)$ is called a weak solution of \eqref{physical}--\eqref{bc} in $D_X$ if the following conditions hold.
\begin{itemize}
\item[(i)] $u\in C(\overline{D_X})\cap L^\infty(D_X)$, $u(x,y)>0$ for $0\le x<X$, $y>0$, and $\partial_yu\in L^\infty(D_X)$. The conditions on $u$ in \eqref{bc} hold in the classical sense, with convergence uniform in $x$ at infinity.
\item[(ii)] $\partial_xu,v\in L^2((a,b)\times(0,L))$ for any $0<a<b<X$ and $0<L<\infty$. Moreover, $\partial_yv=-\partial_xu$ and the trace of $v$ at $y=0$ is $v_0$.
\item[(iii)] For any $\varphi\in C_c^\infty(D_X)$, we have
\begin{equation}\label{physicalweak}
 \iint_{D_X}\left\{\nu|\partial_yu|^{n-1}\partial_yu\,\partial_y\varphi+
 (u\partial_xu+v\partial_yu-U\partial_xU)\varphi\right\}\dx\dy=0 .
\end{equation}
\end{itemize}
\end{definition}

We assume the following condition (H) on the initial and boundary data.
\begin{itemize}
\item[H1.] $U(x)>0$ on $[0,X]$, and $\partial_xU,v_0\in C^1([0,X])$.
\item[H2.] $u_0(0)=0$, $u_0'(0)>0$, $u_0(y)>0$ for $y>0$ and $\lim_{y\to+\infty}u_0(y)=U(0)$. The functions $u_0,u_0'$ and $u_0''$ are bounded and H\"older continuous on $[0,+\infty)$.
\item[H3.] The compatibility condition at $(0,0)$ holds, i.e.,
\begin{equation}\label{compatibility}
 \nu n|u_0'|^{n-1}u_0''-v_0(0)u_0'+U(0)U'(0)=O(y^2)
 \quad \text{as } y\to0.
\end{equation}
\end{itemize}

Now we can state our first result.

\begin{theorem}\label{main}
Let $n>1$ and $\nu>0$. Assume that the condition {\rm(H)} holds. Then on the interval of existence given by Theorem~8.4.13 of \cite{OS}, the weak solution of \eqref{physical}--\eqref{bc} is unique in the sense of Definition~\ref{physicalclass}. More precisely, if $(u_i,v_i)$, $i=1,2$, are two such solutions with the same data, then $u_1=u_2$ everywhere and $v_1=v_2$ almost everywhere. In particular, if
\begin{equation}\label{global}
 \partial_xU\ge0,\quad v_0\le0,\qquad\text{or}\qquad \partial_xU>0 ,
\end{equation}
the conclusion holds for any finite $X>0$ on which the data are given.
\end{theorem}

\begin{remark}\label{remarkmain}
The existence part is due to Oleinik and Samokhin \cite{OS}. In the general case, their result gives a solution for some $X>0$. Theorem~\ref{main} gives an affirmative answer to Open Problem~10 of \cite{OS} on this interval. We do not assume \eqref{finite}, $u_0'\ge0$ on the whole half-line, or $u_0-U(0)\in L^p(\R_+)$ for any finite $p$. Here and below $\R_+=(0,+\infty)$.
\end{remark}

\begin{remark}\label{classremark}
The solution constructed in \cite[pp.~443--444]{OS} satisfies $\partial_yu\ge K>0$ for $0<y<y_0$ with some constants $K,y_0>0$. Definition~\ref{physicalclass} does not require such a lower bound. We will use the estimates of \cite{OS} for one particular solution and compare any other solution with it. In particular, we do not assume that every weak solution is obtained by their regularization procedure.
\end{remark}

Let us explain the main difficulties in the proof of Theorem~\ref{main}. For each solution, set
\begin{equation}\label{vm}
 \psi=\int_0^y u(x,\eta)\dd\eta,\qquad w(x,\psi)=u^2(x,y).
\end{equation}
For simplicity of notation, denote
\begin{equation}\label{notation}
 q=\sqrt w,\quad p=\dpv w,\quad A(p)=|p|^{n-1}p,\quad
 \D=\partial_x+v_0(x)\dpv,\quad c=\frac{\nu}{2^n},\quad F=UU'.
\end{equation}
By \eqref{physical} and \eqref{bc}, we have $\partial_x\psi=v_0-v$ and $\dpv w=2\partial_yu$. Then \eqref{physical}--\eqref{bc} can be reduced to
\begin{equation}\label{trans}
 \begin{cases}
 \D q-c\dpv A(\dpv w)=F/q,\qquad (x,\psi)\in\Omega_X=(0,X)\times\R_+,\\
 w|_{x=0}=w_0(\psi),\qquad w|_{\psi=0}=0,\qquad
 w|_{\psi\to+\infty}=U^2(x),
 \end{cases}
\end{equation}
where $w_0(\int_0^y u_0(\eta)\dd\eta)=u_0^2(y)$. We will justify the transformation for weak solutions in Section~\ref{prelim}.

Let $w$ and $\wb$ be two solutions with the same coefficients and set $r=\sqrt{\wb}$. Subtracting the two equations yields
\begin{equation}\label{diffintro}
 \D(q-r)-c\dpv\left[A(\dpv w)-A(\dpv\wb)\right]
    =-\frac{F}{qr}(q-r).
\end{equation}
Oleinik and Samokhin \cite[(8.4.35), pp.~442--443]{OS} obtained a one-sided $L^1$ contraction estimate by testing with an approximation of the Heaviside function of $w-\wb$. For stratified dilatant fluids, Linkevich, Spiridonov and Chechkin \cite[Theorem~2.1 and Lemma~4.1]{LSC} derived an estimate for the absolute difference. In both arguments finite thickness removes the boundary contribution at infinity. Without \eqref{finite}, a cut-off at large $\psi$ produces a flux term. Convergence of $w$ to $U^2$ alone gives no decay of $\dpv w$. A second difficulty occurs where $U'<0$. There the right hand side of \eqref{diffintro} has the sign of $q-r$, and its coefficient is singular at the wall.

To deal with the second difficulty, we first show that a lower bound of $w$ at a fixed section can be preserved on a short interval in $x$. In particular, we construct a subsolution of the form
\[
          \alpha(\psi-\ell)+B(\psi-\ell)^{3/2},\qquad \ell<\psi<h .
\]
For fixed $\ell>0$, the comparison is made away from the degenerate boundary. The constants $\alpha,B,h$ can be chosen independently of $\ell$. Letting $\ell$ tend to zero, we obtain the desired lower bound. Near the boundary we first consider $w-\wb$ as a multiplier for \eqref{diffintro}. For smooth functions, we observe that
\begin{equation}\label{obs}
 (w-\wb)\D(q-r)
  =\D\left(\frac{(q-r)^2(q+2r)}3\right)-(q-r)^2\D r .
\end{equation}
The relative entropy used by Li and Wang \cite[(2.1)--(2.2)]{LW} for the steady Prandtl suction profile is twice the cubic expression in \eqref{obs}. Here the reference solution may depend on $x$, and the shear may vanish away from the wall. We use the two one-sided parts of this entropy near the wall, where the positive shear of the reference solution gives a coercive estimate for the flux difference. The last term in \eqref{obs} involves only derivatives of the reference solution. We justify the identity for weak solutions in Sections~\ref{prelim} and~\ref{energy}. Away from the wall we multiply the equation by the corresponding part of $q-r$ with an integrable weight. This avoids imposing a lower bound on the shear or a rate of convergence at infinity.

Two further difficulties arise in proving stability. The inlet order used in the comparison need not be preserved under a perturbation. Moreover, a small error at a fixed value of $\psi$ need not give a small error at the same height $y$. For the first, we add a translated weight to a fixed integrable weight. Estimates uniform in the translation control the error on every unit interval away from the wall. For the second we introduce a small negative power of $\psi$ into the energy near the boundary. Finally, a local sign estimate recovers the absolute difference of the wall stresses as a boundary term. We obtain the following result in the original variables. In comparing different power laws we use the same nondimensionalization throughout. For fixed shear rate and stress scales $S_*$ and $T_*$, the dimensional law $\tau=K_n|s|^{n-1}s$ has dimensionless coefficient $\nu=K_n S_*^n/T_*$.

\begin{theorem}\label{stable}
Let $X>0$ and fix a weak solution $(\ub,\vb)$ as in Definition~\ref{physicalclass}. Denote its data by $(\bar u_0,\bar U,\bar v_0,\bar\nu,\bar n)$, with $\bar n>1$. Assume that
\begin{equation}\label{physicalref}
 \partial_y\ub\ge K>0,\qquad
 \partial_x\ub\in L^2((0,X)\times(0,b)),\qquad
 \inf_{[0,X]\times[b,\infty)}\ub>0
\end{equation}
for some $b>0$, the shear bound being imposed on $(0,X)\times(0,b)$. Consider weak solutions $(u,v)$ on the same interval, with $n>1$, $\nu>0$, satisfying for fixed $B\ge1$ and $0<m\le1$,
\begin{equation}\label{family}
 \begin{aligned}
 &\|u\|_\infty+\|\partial_yu\|_\infty+\|F\|_\infty+\|v_0\|_\infty\le B,\\
 &u_0(y)\ge m\min\{y,1\},\qquad y\ge0 .
 \end{aligned}
\end{equation}
Write $F=UU'$, $\bar F=\bar U\bar U'$, and set
\begin{align}
 d&=\|u_0-\bar u_0\|_\infty+\|F-\bar F\|_{L^1(0,X)}
     +\|v_0-\bar v_0\|_{L^1(0,X)}\notag\\
   &\qquad+|\nu-\bar\nu|+|n-\bar n| .\label{physicald}
\end{align}
Define the wall shear stress by $\tau_w=\nu A(\partial_yu)|_{y=0}$, and define $\bar\tau_w$ with the corresponding barred parameters. Existence of the traces is proved in Section~\ref{stabsec}. There exist $\delta\in(0,1]$, $C,\Lambda>0$ and $\gamma_0\in(0,1/2)$ such that, if $d\le\delta$, then
\begin{equation}\label{physicalgain}
 \begin{aligned}
 &\left(\int_0^X\!\int_0^\infty e^{-\Lambda y}|u-\ub|^2\dy\dx\right)^{1/2}
      +\|\tau_w-\bar\tau_w\|_{L^1(0,X)}\\
 &\qquad+\|\partial_yu(\cdot,0)-\partial_y\ub(\cdot,0)\|_{L^1(0,X)}\le C d .
 \end{aligned}
\end{equation}
Moreover, for any $L>0$ and $0<\gamma\le\gamma_0$,
\begin{equation}\label{physicalholder}
 \sup_{0\le x\le X,\ 0\le y\le L}|u(x,y)-\ub(x,y)|\le C_L d^{\,2/(5-2\gamma)}.
\end{equation}
In addition, $\|u-\ub\|_{L^\infty(D_X)}\to0$ as $d\to0$.
The constants, including $\gamma_0$, depend only on $X,B,m$ and the fixed reference solution and its data. The constant $C_L$ also depends on $L$ and is uniform for $0<\gamma\le\gamma_0$.
\end{theorem}

\begin{remark}
Theorem~\ref{stable} is an a priori stability result on a common interval of existence. The reference solution given by \cite[Theorem~8.4.13]{OS} satisfies \eqref{physicalref} on every shorter interval. The lower bound in \eqref{family} is an assumption on the perturbed inlet. Under the smallness condition on $d$, we prove in Section~\ref{stabsec} that $u(x,y)\ge c_0\min\{y,1\}$ throughout the common interval, with a possibly smaller constant $c_0>0$. The outer flow is also controlled by $d$. Indeed, $|U(0)-\bar U(0)|\le\|u_0-\bar u_0\|_\infty$ and
\[
 U^2(x)-\bar U^2(x)=U^2(0)-\bar U^2(0)+2\int_0^x(F-\bar F)\dd s .
\]
The positive minimum of $\bar U$ thus gives $\|U-\bar U\|_\infty\le Cd$ for $d$ small.
\end{remark}

When $F\ge0$, the term $F/(qr)$ in \eqref{diffintro} gives quantitative decay. We control the flux at infinity by an averaged estimate deduced from inlet matching alone. On $\{q>r\}$ the additional bound $qr\le q^2$ improves the one-sided factor when the first inlet has the smaller supremum and $U$ increases. No reference solution is needed for these estimates.
\begin{definition}\label{vmclass}
Let $U\in C^1[0,X]$ be positive and $v_0\in C[0,X]$. We say that $w$ belongs to $\mathcal W_X$ if $w\in C(\overline{\Omega_X})\cap L^\infty(\Omega_X)$, $w(x,0)=0$, $w(x,\psi)>0$ for $0\le x<X$, $\psi>0$, $\dpv w\in L^\infty(\Omega_X)$, and
\begin{equation}\label{weak}
 \iint_{\Omega_X}\left\{-q\D\phi+cA(\dpv w)\dpv\phi-\frac{F}{q}\phi\right\}\dx\dpsi=0
 \quad\text{for any }\phi\in C_c^\infty(\Omega_X).
\end{equation}
The initial value is the continuous trace $w(0,\cdot)$. We prescribe it separately, as well as the matching condition at infinity whenever it is needed.
\end{definition}

\begin{theorem}\label{l1}
Let $F=UU'\ge0$ and let $w_1,w_2\in\mathcal W_X$ have the same $U,v_0,\nu,n$, with $w_i(0,\psi)\to U^2(0)$ as $\psi\to\infty$. For $q_i=\sqrt{w_i}$ set
\[
 M_i=\|q_i(0,\cdot)\|_{L^\infty(\R_+)},\quad
 Q_i(x)=\sqrt{M_i^2+U^2(x)-U^2(0)},\quad i=1,2 .
\]
Write $m=\min\{M_1,M_2\}$, $Q_*=\min\{Q_1,Q_2\}$, $z=q_1-q_2$ and $I_+(x)=\int_0^\infty z_+(x,\psi)\dpsi$, where $z_+=\max\{z,0\}$. For $0\le x\le X$ we have
\begin{align}
 I_+(x)&\le\frac{M_1+m}{Q_1(x)+Q_*(x)}\,I_+(0)
                    &&\text{if }I_+(0)<\infty,\label{contraction}\\
 \|z(x,\cdot)\|_1&\le\frac{M_1+M_2}{Q_1(x)+Q_2(x)}\,\|z(0,\cdot)\|_1
                    &&\text{if }z(0,\cdot)\in L^1(\R_+).\label{bothcontraction}
\end{align}
Equal inlet data imply $w_1=w_2$. If $U(x)>U(0)$, each inequality is strict provided the corresponding inlet integral is finite and positive.
\end{theorem}
\begin{remark}
For $U(x)>U(0)$ and $M_1<M_2$, the first factor $M_1/Q_1(x)$ is strictly smaller than the second. If neither inlet exceeds $U(0)$, both factors equal $U(0)/U(x)$. Neither integrability of the individual inlet defects nor a sign condition on $v_0$ is required. See Corollary~\ref{disswall} for the wall stress estimate. Under {\rm H1} and \eqref{global}, Propositions~\ref{sharpfactors} and~\ref{attainment} show that both factors are optimal and are attained precisely when $U(x)=U(0)$.
\end{remark}

Section~\ref{prelim} gives the comparison principle. In Sections~\ref{barrier} and~\ref{energy} we establish the lower bounds and prove comparison and uniqueness. Section~\ref{stabsec} treats stability and wall stress. Section~\ref{contractsec} proves Theorem~\ref{l1}, gives an example with nonmonotone inflow and studies optimality and attainment.

\section{Preliminaries}\label{prelim}
Hereafter, $C$ denotes a generic positive constant which may be different from line to line. We write $f\lesssim g$ if $f\le Cg$, and $f\sim g$ if $f\lesssim g$ and $g\lesssim f$ for two nonnegative functions $f$ and $g$. For convenience, we use the convention
\[
       s_+=\max\{s,0\},\qquad s_-=\min\{s,0\}.
\]
In particular, $s_-$ is nonpositive. The letter $\sigma$ stands for either $+$ or $-$.

\subsection{The von Mises transformation}

\begin{proposition}\label{vmprop}
Let $(u,v)$ be a weak solution of \eqref{physical}--\eqref{bc} in the sense of Definition~\ref{physicalclass}. Then the function $w$ defined by \eqref{vm} belongs to $\mathcal W_{X_1}$ for any $0<X_1<X$ and satisfies the initial and boundary conditions in \eqref{trans}. Furthermore, if two such solutions with the same $v_0$ give the same $w$, then the two solutions coincide.
\end{proposition}
\begin{proof}
Denote
\[
  \Psi(x,y)=\int_0^y u(x,\eta)\dd\eta,\qquad
  \Psi(x,Y(x,\psi))=\psi .
\]
For $x\le X_1$ we have $u(x,y)>0$ when $y>0$. Thus $\Psi$ is strictly increasing in $y$. From $\min_{[0,X_1]}U>0$ and the uniform convergence of $u$ towards $U$, we know that $\Psi(x,y)$ tends to $+\infty$ uniformly in $x\in[0,X_1]$. It follows that $Y$ is continuous and bounded on $[0,X_1]\times[0,L]$ for each $L>0$. Moreover, $Y(x,\psi)\ge\psi/\|u\|_\infty$. Thus $q=u(x,Y(x,\psi))$ satisfies the desired boundary conditions.

By the second equation of \eqref{physical} and the boundary condition of $v$, we get
\begin{equation}\label{psiidentity}
 \partial_x\Psi=\int_0^y \partial_xu(x,\eta)\dd\eta=v_0-v,
 \qquad \partial_y\Psi=u,\qquad \dpv w=2(\partial_yu)(x,Y(x,\psi)).
\end{equation}
The first identity follows from Fubini's theorem and the trace of $v$. For the last one, we apply the one-dimensional chain rule to $q^2$ on compact subintervals of $\R_+$ for almost every $x$. In particular, $\norm{\dpv w}_\infty\le2\norm{\partial_yu}_\infty$.

For any $\phi\in C_c^\infty(\Omega_{X_1})$, set $\varphi(x,y)=\phi(x,\Psi(x,y))$. The support of $\varphi$ is a compact subset of $D_{X_1}$. By \eqref{psiidentity} we have
\[
 \partial_x\varphi=(\partial_x\phi)(x,\Psi)+(v_0-v)(\dpv\phi)(x,\Psi),
 \qquad \partial_y\varphi=u(\dpv\phi)(x,\Psi).
\]
Note that $\varphi$ is continuous, $\partial_x\varphi\in L^2$ and $\partial_y\varphi$ is continuous. Hence $\varphi$ is an admissible test function in \eqref{physicalweak} by an approximation argument. Using $\dpsi=u\dy$ for fixed $x$ and integrating by parts, we obtain
\begin{align}
 -\iint_{\Omega_{X_1}}q\D\phi\dx\dpsi
  &=-\iint_{D_{X_1}}(u^2\partial_x\varphi+uv\partial_y\varphi)\dx\dy \notag\\
  &=\iint_{D_{X_1}}(2u\partial_xu+v\partial_yu+u\partial_yv)\varphi\dx\dy\notag\\
  &=\iint_{D_{X_1}}(u\partial_xu+v\partial_yu)\varphi\dx\dy .\label{pull}
\end{align}
On the other hand, by \eqref{psiidentity}, one has
\[
 \iint_{\Omega_{X_1}}\left(cA(p)\dpv\phi-\frac Fq\phi\right)\dx\dpsi
   =\iint_{D_{X_1}}\big(\nu A(\partial_yu)\partial_y\varphi-F\varphi\big)\dx\dy .
\]
Combining the above two equalities with \eqref{physicalweak} gives \eqref{weak}.

Finally, for $0<\delta<\psi$ we have
\[
 Y(x,\psi)-Y(x,\delta)=\int_\delta^\psi\frac{\dd\eta}{q(x,\eta)}.
\]
Letting $\delta\to0$, we get
\begin{equation}\label{recover}
 Y(x,\psi)=\int_0^\psi\frac{\dd\eta}{q(x,\eta)},\qquad
 u(x,y)=q(x,\Psi(x,y)),\qquad v=v_0-\partial_x\Psi .
\end{equation}
Consequently, for a given $v_0$, the equality of the two transformed solutions implies first the equality of the inverse functions $Y_1,Y_2$, and then the equality of $u_1,u_2$ and that of $v_1,v_2$ almost everywhere. This completes the proof.
\end{proof}

\subsection{The comparison principle}

For a second solution, a bar will denote its own data, so that $\overline{\D}=\partial_x+\bar v_0\dpv$, $\bar F=\bar U\bar U'$ and $\pb=\dpv\wb$. We use the following assumption on the reference solution $\wb$, where $r=\sqrt{\wb}$. For some $0<r_0\le1$ and $k,\kappa,C_0>0$,
\begin{align}
 &\wb(x,\psi)\ge k\min\{\psi,r_0\},\qquad 0\le x<X,\quad\psi>0,\label{ref1}\\
 &\pb(x,\psi)\ge\kappa,\qquad 0<x<X,\quad 0<\psi<r_0 .\label{ref2}
\end{align}
On the latter strip, $\overline{\D} r$ is represented by a function satisfying
\begin{equation}\label{weakref}
 \begin{aligned}
 &|\overline{\D}r|\le f+C_0\psi^{-1/2}+C_0 M(x)\psi^{-1/4},\\
 &\int_0^{r_0}\frac{f^2(x,\psi)}{\sqrt\psi}\dpsi\le C_0 M^2(x),\qquad M\in L^2(0,X),
 \end{aligned}
\end{equation}
where $f$ and $M$ are nonnegative. All derivative bounds hold almost everywhere. Lemma~\ref{reference} below gives these estimates in terms of the physical velocity.

\begin{theorem}\label{cp}
Let $w,\wb\in\mathcal W_X$ with the same $n,\nu$ and possibly different $U,v_0$. Assume \eqref{ref1}--\eqref{weakref}. Put
\begin{equation}\label{Rcompare}
 R=F-\bar F-\tfrac12(v_0-\bar v_0)\pb .
\end{equation}
Then for $0\le x\le X$,
\begin{equation}\label{order}
 \begin{aligned}
 w(0,\cdot)\le\wb(0,\cdot),\quad R\le0
    &\quad\Longrightarrow\quad w(x,\cdot)\le\wb(x,\cdot),\\
 w(0,\cdot)\ge\wb(0,\cdot),\quad R\ge0
    &\quad\Longrightarrow\quad w(x,\cdot)\ge\wb(x,\cdot).
 \end{aligned}
\end{equation}
Here the sign condition on $R$ holds almost everywhere in $\Omega_X$.
\end{theorem}
\begin{remark}
Only $\wb$ is assumed to satisfy \eqref{ref1}--\eqref{weakref}. We therefore prove the two assertions separately. If $v_0=\bar v_0$, only the order of $F,\bar F$ matters, and both may change sign. More generally, $\bar F-F\ge\frac12\|\pb\|_\infty|v_0-\bar v_0|$ suffices for the first sign condition. The order in \eqref{order} is taken at the same $\psi$. Its meaning in physical variables is given in Corollary~\ref{wallorder}.
\end{remark}

We verify the hypotheses on the reference solution directly in the original variables.
\begin{lemma}\label{reference}
Let $(\ub,\vb)$ be a weak solution in Definition~\ref{physicalclass} satisfying \eqref{physicalref}. On every shorter interval $[0,X_1]$, $0<X_1<X$, its transform $\wb$ belongs to $\mathcal W_{X_1}$ and satisfies \eqref{ref1}--\eqref{weakref} with constants independent of $X_1$.
\end{lemma}
\begin{proof}
Let $\overline\Psi,\overline Y$ correspond to $(\ub,\vb)$ as in Proposition~\ref{vmprop}. On $0<y<b$, the wall condition and \eqref{physicalref} give
\[
 Ky\le\ub(x,y)\le\|\partial_y\ub\|_\infty y,\qquad
 \tfrac12 Ky^2\le\overline\Psi(x,y)\le\tfrac12\|\partial_y\ub\|_\infty y^2.
\]
Take $0<r_0<\min\{1,Kb^2/2\}$. For $0<\psi<r_0$ we have $\overline Y<b$, $\overline Y\sim r\sim\sqrt\psi$ and $\pb\ge 2K$ by \eqref{psiidentity}. For $\psi\ge r_0$ we have $\overline Y\ge r_0/\|\ub\|_\infty$. Thus the lower bounds for $\ub$ on $y<b$ and $y\ge b$ yield \eqref{ref1}. Changing variables in the last integral of \eqref{pull}, we obtain in distributions
\[
 \overline{\D} r=\left(\partial_x\ub+\frac{\vb\partial_y\ub}{\ub}\right)(x,\overline Y(x,\psi)).
\]
Set $M(x)=\|\partial_x\ub(x,\cdot)\|_{L^2(0,b)}$ and $f(x,\psi)=|\partial_x\ub(x,\overline Y(x,\psi))|$. Then
\begin{align*}
 |\vb(x,y)|&\le\|\bar v_0\|_\infty+\sqrt y\,M(x),\qquad 0<y<b,\\
 \int_0^{r_0}\frac{f^2}{\sqrt\psi}\dpsi
 &=\int_0^{\overline Y(x,r_0)}|\partial_x\ub(x,y)|^2
        \frac{\ub(x,y)}{\sqrt{\overline\Psi(x,y)}}\dy\le C M(x)^2 ,
\end{align*}
where $M\in L^2(0,X)$ by \eqref{physicalref}. Since $\overline Y\sim\sqrt\psi$, the term $|\vb\partial_y\ub/\ub|$ evaluated at $y=\overline Y$ is bounded by $C\psi^{-1/2}+CM(x)\psi^{-1/4}$. This proves \eqref{weakref} with the asserted uniformity.
\end{proof}

\begin{remark}
A transformed weak solution in the sense of \cite[pp.~419--420]{OS} belongs to $\mathcal W_{X_1}$. Indeed, $\partial_x\sqrt w=\partial_xw/(2\sqrt w)$ is locally integrable in $\Omega_X$, and division of (8.4.7) in \cite{OS} by two followed by integration by parts gives \eqref{weak}. Hence, whenever a physical reference solution as in Lemma~\ref{reference} is available on shorter intervals, Theorem~\ref{cp} gives uniqueness also in that transformed class for the corresponding inlet data.
\end{remark}

\subsection{Some identities for weak solutions}\label{chain}
The transformed equation is doubly nonlinear. For comparison principles and $L^1$ estimates we refer to \cite{Bam,BS,MM,Otto,Vest}. The inhomogeneous comparison result in \cite[Corollary~4.3]{BS} assumes a positive lower bound for the supersolution on the lateral boundary. For a time-independent vector field and time-independent sources, Vestberg \cite[Theorems~2.7 and~2.8]{Vest} proves comparison for ordered data and uniqueness for homogeneous Dirichlet data.

Even if $v_0=0$, two difficulties remain. For the evolution term $\partial_x(w^\alpha)$ with $\alpha=1/2$, the source exponent $(\alpha+1)/\alpha$ in \cite[Theorem~2.7]{Vest} is $3$. Since the reference solution satisfies $r\sim\sqrt\psi$ near the wall, $\bar F(x)/r(x,\cdot)$ fails to belong to $L^3(0,r_0)$ at every section where $\bar F(x)\ne0$. Moreover, even for the same pressure gradient, on $\{q>r\}$ we have
\[
       \frac Fq-\frac Fr=-\frac{F(q-r)}{qr}>0\qquad\text{if }F<0 .
\]
Thus the source difference can increase the positive part, with a coefficient singular at the wall. We control this term in \eqref{potential}--\eqref{interpolate}. At infinity $|q-r|$ need not be integrable. We first justify the chain rules used below, since $\partial_x q$ is only a distribution in Definition~\ref{vmclass}.

\begin{lemma}\label{chainlemma}
Let $Q\Subset\Omega_X$ be an open rectangle. Assume that $f$ is continuous in $Q$, $\dpv f\in L^\infty_{\loc}(Q)$ and
\begin{equation}\label{chainpde}
     \D f=c\dpv B+g,\qquad B\in L^\infty_{\loc}(Q),\quad g\in L^1_{\loc}(Q)
\end{equation}
in the sense of distributions. If $J\in C^2(\R)$, then
\begin{equation}\label{chainformula}
 \D J(f)-c\dpv(J'(f)B)+cJ''(f)B\dpv f=J'(f)g
\end{equation}
in $\mathcal D'(Q)$. Moreover, if $r$ is continuous with $\dpv r\in L^\infty_{\loc}(Q)$ and $\D r\in L^1_{\loc}(Q)$, then
\begin{equation}\label{chainformula2}
 \D G(f,r)-c\dpv(G_f(f,r)B)+cB\dpv G_f(f,r)
   =G_f(f,r)g+G_r(f,r)\D r
\end{equation}
for any $G\in C^2(\R^2)$.
\end{lemma}
\begin{proof}
Let $\eta_\eps$ be a standard mollifier in $(x,\psi)$ and denote by $f^\eps$ the convolution of $f$ with $\eta_\eps$. For each fixed $Q'\Subset Q$ and $\eps$ small enough, \eqref{chainpde} implies
\[
 \D f^\eps=c\dpv B^\eps+g^\eps+R^\eps,\qquad
 R^\eps=v_0(\dpv f)^\eps-(v_0\dpv f)^\eps .
\]
Denoting by $\omega_{v_0}$ the modulus of continuity of $v_0$, we have
\[
 \norm{R^\eps}_{L^\infty(Q')}\le\omega_{v_0}(\eps)\norm{\dpv f}_{L^\infty(Q'')}
       \longrightarrow0
\]
for $Q'\Subset Q''\Subset Q$. Similarly, $\D r^\eps\to\D r$ in $L^1(Q')$. It is easy to see that
\begin{align*}
 &(f^\eps,r^\eps)\longrightarrow(f,r)\quad\text{uniformly on } Q',\\
 &(\dpv f^\eps,\dpv r^\eps,B^\eps)
 \longrightarrow(\dpv f,\dpv r,B)\quad\text{in } L^2(Q').
\end{align*}
Applying the chain rule to $G(f^\eps,r^\eps)$ and integrating by parts once with respect to $\psi$, we obtain
\begin{align*}
 &\D G(f^\eps,r^\eps)-c\dpv(G_f(f^\eps,r^\eps)B^\eps)
 +cB^\eps\dpv G_f(f^\eps,r^\eps)\\
 &\qquad=G_f(f^\eps,r^\eps)(g^\eps+R^\eps)+G_r(f^\eps,r^\eps)\D r^\eps .
\end{align*}
Passing to the limit as $\eps\to0$ gives \eqref{chainformula2}. Taking $G(f,r)=J(f)$, we get \eqref{chainformula} as well.
\end{proof}

\begin{remark}\label{truncchain}
We will also use \eqref{chainformula} and \eqref{chainformula2} for $J(f)=f_\sigma^2/2$ and $G(f,r)=f_\sigma^2(f+3r)/3$, respectively. Mollify $a\mapsto a_\sigma^2$ in one dimension. The first derivatives converge locally uniformly. The second derivatives are uniformly bounded and converge for $a\ne0$. On $\{f=0\}$ their contribution vanishes since $\dpv f=0$ almost everywhere there. In particular,
\[
 \dpv(f^\eps)_\pm=\one_{\{\pm f^\eps>0\}}\dpv f^\eps
 \longrightarrow\one_{\{\pm f>0\}}\dpv f\qquad\text{in }L^2(Q').
\]
Here we used the strong convergence of $\dpv f^\eps$ and the absolute continuity of $f$ in $\psi$ for almost every $x$.
\end{remark}

\section{Lower bounds of weak solutions}\label{barrier}

Let $w$ and $\wb$ satisfy the hypotheses of Theorem~\ref{cp}. If $w>\wb$, the lower bound of $\wb$ in \eqref{ref1} is also a lower bound of $w$. However, to prove the second assertion of \eqref{order}, we have to estimate the difference on the set where $w<\wb$. In this case the lower bound of $w$ is unknown. The main purpose of this section is to prove the following proposition.

\begin{proposition}\label{lower}
Let $w\in\mathcal W_X$, $k>0$ and $0<r_0\le1$. Assume that for some $0\le s<X$,
\begin{equation}\label{sectionbound}
         w(s,\psi)\ge k\min\{\psi,r_0\},\qquad \psi>0.
\end{equation}
There exist positive constants $h,\tau$ with $2h<r_0$, independent of $s$, such that for $s\le x\le\min\{s+\tau,X\}$,
\begin{equation}\label{lower2}
 w(x,\psi)\ge
 \begin{cases}
  k\psi/32,&0\le\psi<h,\\
  kh/8,&\psi\ge h.
 \end{cases}
\end{equation}
Here $h,\tau$ depend only on $n,\nu,k,r_0,\|F\|_\infty$ and $\|v_0\|_\infty$.
\end{proposition}

We first give a local comparison lemma on a bounded rectangle away from $\psi=0$.

\begin{lemma}\label{local}
Let $Q=[s,t]\times[d,e]$, $0\le s<t<X$, $0<d<e<+\infty$, and $w\in\mathcal W_X$. Suppose that $b\in C(Q)$, $b\in C^{1,2}$ in the interior of $Q$ where $b>0$, and
\begin{equation}\label{sub}
      \D b-2c\sqrt b\,\dpv A(\dpv b)\le2F
       \quad\text{in }\operatorname{int}Q\cap\{b>0\}.
\end{equation}
If $b(s,\psi)\le w(s,\psi)$ for $d\le\psi\le e$ and
\[
 b(x,d)<w(x,d),\qquad b(x,e)<w(x,e),\qquad s\le x\le t,
\]
then $b\le w$ in $Q$.
\end{lemma}
\begin{proof}
Since $d>0$, we have $\mu=\min_Q w>0$. In $\{b>\mu/2\}$, set
\[
  l=\sqrt b,\qquad f=l-q,\qquad B_1=A(\dpv b)-A(\dpv w).
\]
Dividing \eqref{sub} by $2l$ and subtracting the first equation in \eqref{trans}, we get
\begin{equation}\label{localdiff}
 \D f-c\dpv B_1=F(1/l-1/q)-g_b,\qquad
 g_b=\frac{2F-\D b+2cl\dpv A(\dpv b)}{2l}\ge0 .
\end{equation}
Note that $g_b$ is locally bounded in the above open set.

For $\delta>0$, take a smooth nondecreasing function $\theta_\delta$ such that
\begin{equation}\label{approx}
 \theta_\delta(a)=0\ \text{for }a\le\delta,\qquad
 \theta_\delta(a)=1\ \text{for }a\ge2\delta,\qquad
 0\le\theta_\delta'\le C/\delta .
\end{equation}
Denote $J_\delta(a)=\int_0^a\theta_\delta(\xi)\dd\xi$. Applying Lemma~\ref{chainlemma} to \eqref{localdiff}, we have
\begin{align}
 \D J_\delta(f)-c\dpv(\theta_\delta(f)B_1)
   +c\theta_\delta'(f)B_1\dpv f
 &\le\theta_\delta(f)F(1/l-1/q)\notag\\
 &\le\frac{\|F\|_\infty}{\mu}f_+ .\label{localid}
\end{align}
In the last inequality, we have used the fact that $l>q\ge\sqrt\mu$ on the support of the nonzero multiplier. For $b\le\mu/2$ all the terms in \eqref{localid} are extended by zero. This is well defined since they vanish already where $\mu/2<b<\mu$.

For fixed $s<s'<t'<t$, the support of $f_+$ in $[s',t']\times[d,e]$ is contained in a compact subset of $\operatorname{int}Q\cap\{b>\mu/2\}$. On this subset we have
\begin{align}
 B_1\dpv f
 &=\frac1{2l}\big(A(\dpv b)-A(p)\big)(\dpv b-p)
       -\frac{B_1p}{2lq}f\notag\\
 &\ge-C_{Q,s',t'}|f|,\label{Katoerror}
\end{align}
where we have used the monotonicity of $A$. Thus
\[
  \theta_\delta'(f) B_1\dpv f\ge
      -C_{Q,s',t'}\one_{\{\delta<f<2\delta\}} .
\]
The right hand side converges to zero in $L^1([s',t']\times[d,e])$ by the dominated convergence theorem. Integrating \eqref{localid} with respect to $(x,\psi)$, we get, by letting $\delta\to0$,
\begin{equation}\label{localgr}
 I(t')\le I(s')+\frac{\|F\|_\infty}{\mu}\int_{s'}^{t'} I(x)\dx,\qquad
 I(x)=\int_d^e\big(\sqrt{b_+}-q\big)_+(x,\psi)\dpsi .
\end{equation}
Here the two boundary terms in $\psi$ vanish due to the strict inequalities on the lateral boundaries. One can first use smooth cut-off functions in $x$ and then take limits by the continuity of $J_\delta(f)$ up to the two sections. Since $I$ is continuous and $I(s)=0$, letting $s'\to s$ in \eqref{localgr} and using Gronwall's inequality, we get $I(t')=0$. The proof is completed by continuity.
\end{proof}

\begin{proof}[Proof of Proposition~\ref{lower}]
Let $V=\|v_0\|_\infty$, $P_*=\|F\|_\infty$ and $\alpha=k/32$. Choose $B>0$ sufficiently large and then $0<h<r_0/2$ sufficiently small such that
\begin{equation}\label{constants}
  \frac32 cn B\alpha^{n-1/2}\ge2\alpha V+2P_*,
     \qquad \frac32 B\sqrt h\le\alpha .
\end{equation}

\noindent\textit{Step 1. Estimate of $w$ for $\psi\ge h$.}
For any $\xi\ge h$, set
\[
 d=\frac h2,\qquad m=\frac{kh}{4},\qquad
 b_\xi(x,\psi)=m\left(1-\frac{(\psi-\xi)^2}{d^2}\right)-\Lambda(x-s)
\]
on $[\xi-d,\xi+d]$, where $\Lambda$ will be determined later. It follows from \eqref{sectionbound} that $w(s,\psi)\ge kh/2>m$ in this interval. Clearly $b_\xi(x,\xi\pm d)\le0$ for $x\ge s$. Since
\[
 |\dpv b_\xi|\le\frac{2m}d,\qquad
 \partial_\psi^2 b_\xi=-\frac{2m}{d^2},
\]
wherever $b_\xi>0$ we have
\[
 \D b_\xi-2c\sqrt{b_\xi}\dpv A(\dpv b_\xi)
 \le -\Lambda+\frac{2mV}{d}+2cn\sqrt m
       \left(\frac{2m}{d}\right)^{n-1}\frac{2m}{d^2}.
\]
Taking
\begin{equation}\label{tau}
 \Lambda=1+2P_*+\frac{2mV}{d}+2cn\sqrt m
       \left(\frac{2m}{d}\right)^{n-1}\frac{2m}{d^2},
 \qquad \tau=\frac{m}{2\Lambda},
\end{equation}
we see that \eqref{sub} is satisfied. Applying Lemma~\ref{local} in each rectangle with $s<t<X$, $t-s\le\tau$, we obtain
\begin{equation}\label{capresult}
 w(x,\xi)\ge b_\xi(x,\xi)\ge\frac m2=\frac{kh}{8},\qquad s\le x\le t .
\end{equation}
It should be pointed out that the constant $\mu$ in \eqref{localgr} may depend on $\xi$. However, the conclusion $I=0$ holds for each $\xi$, while both $\Lambda$ and $\tau$ in \eqref{tau} are independent of $\xi$. Hence \eqref{capresult} holds for all $\xi\ge h$ with the same $\tau$.

\smallskip
\noindent\textit{Step 2. Estimate of $w$ for $0<\psi<h$.}
For any $0<\ell<h$, let
\begin{equation}\label{wallsub}
 b_\ell(\psi)=\alpha(\psi-\ell)+B(\psi-\ell)^{3/2},\qquad \ell\le\psi\le h.
\end{equation}
In view of \eqref{constants}, $\alpha\le b_\ell'\le2\alpha$. By \eqref{sectionbound} and \eqref{capresult},
\begin{align*}
 b_\ell(\psi)&\le 2\alpha\psi\le w(s,\psi),\\
 b_\ell(\ell)&=0<w(x,\ell),\qquad
 b_\ell(h)\le 2\alpha h<kh/8\le w(x,h).
\end{align*}
Furthermore, for $\ell<\psi<h$,
\begin{align*}
 2c\sqrt{b_\ell}\dpv A(b_\ell')
 &=2cn\sqrt{b_\ell}(b_\ell')^{n-1}\frac{3B}{4\sqrt{\psi-\ell}}\\
 &\ge\frac32 cnB\alpha^{n-1/2}\ge 2\alpha V+2P_* .
\end{align*}
The power $3/2$ makes the lower bound for $\sqrt{b_\ell}\,b_\ell''$ independent of $\ell$. Thus $\D b_\ell-2c\sqrt{b_\ell}\dpv A(b_\ell')\le2F$. For each fixed $\ell>0$ we first apply Lemma~\ref{local} on $[s,t]\times[\ell,h]$. The initial positive part in \eqref{localgr} vanishes, so no uniform bound on the Gronwall constant as $\ell\downarrow0$ is needed. Letting $\ell\downarrow0$ after comparison gives $w(x,\psi)\ge\alpha\psi$ for $0\le\psi\le h$. Together with Step 1 and the continuity of $w$, this proves \eqref{lower2}.
\end{proof}

\section{Comparison and uniqueness}\label{energy}

\subsection{An energy identity for two different sets of data}

We make the estimates for different data from the beginning. Assume that $w,\wb$ satisfy Definition~\ref{vmclass} with their respective coefficients, and that \eqref{ref1}--\eqref{weakref} hold for $\wb$. Set
\[
 z=q-r,\qquad S=q+r,\qquad W=w-\wb=Sz,\qquad
 \mathcal P(t)=\nu\,2^{-n}|t|^{n-1}t .
\]
Use $\overline{\mathcal P}$ for the same function with $\bar\nu,\bar n$. Subtraction gives
\begin{align}
 &\D z-\dpv B_0=-\frac{Fz}{qr}+\frac{R}{r},\qquad
 B_0=\mathcal P(p)-\overline{\mathcal P}(\pb)=a\dpv W+J,\label{diffeq}\\
 &a=cn\int_0^1|\pb+\theta(p-\pb)|^{n-1}\dd\theta,\qquad
 J=\mathcal P(\pb)-\overline{\mathcal P}(\pb),\label{constitutive}
\end{align}
where $R$ is given by \eqref{Rcompare}. Indeed,
$\D r=\overline{\D}r+(v_0-\bar v_0)\pb/(2r)$.
In particular, the bound \eqref{weakref} holds for $\D r$ as well, upon increasing $C_0$. Write
\[
 H(x)=|F(x)-\bar F(x)|+|v_0(x)-\bar v_0(x)|,\qquad
 \eta=|\nu-\bar\nu|+|n-\bar n|.
\]
In the estimates below the exponents and viscosities range over compact subintervals of $(1,\infty)$ and $(0,\infty)$, respectively, with $|n-\bar n|\le1/2$. Constants may depend on these intervals, $X$, the bounds in \eqref{ref1}--\eqref{weakref}, and upper bounds for the two solutions, their $\psi$-derivatives, the wall velocities and the pressure gradients.

Fix $0\le s<t<X$ and $0<2h<r_0$. For $\sigma=+,-$ put $W_\sigma=Sz_\sigma$ and $G_\sigma=\{z_\sigma\ne0\}$. We shall only use the following bounds on $G_\sigma$ for $s<x<t$,
\begin{equation}\label{both}
 \begin{cases}
 C^{-1}\sqrt\psi\le q,r\le C\sqrt\psi,&0<\psi\le2h,\\
 C_h^{-1}\le q,r\le C_h,&\psi\ge h.
 \end{cases}
\end{equation}
The constants in the energy estimates may also depend on $h$ and the constants in \eqref{both}. The upper bounds follow from the boundedness of $w,\wb,p,\pb$ and the boundary conditions. On $G_+$ the lower bounds follow from $q>r$ and \eqref{ref1}. On $G_-$ we shall use Proposition~\ref{lower}.

Fix a smooth function $0\le\beta_0\le1$ equal to one on $[0,1]$ and zero on $[2,\infty)$. Put $\beta(\psi)=\beta_0(\psi/h)$, so $|\beta'|\le C/h$. For $0\le\gamma<1/2$ and $\xi\ge0$ set
\begin{align}
 &\rho_\xi(\psi)=e^{-\psi}+\exp\big(-\sqrt{1+(\psi-\xi)^2}\big),
 \qquad b_\gamma=\beta\psi^{-\gamma},\qquad m_\xi=(1-\beta)\rho_\xi,\label{weights}\\
 &L=b_\gamma+\frac{m_\xi}S,\qquad
 T_\sigma=b_\gamma W_\sigma+m_\xi z_\sigma=LW_\sigma.\label{multipliers}
\end{align}
In particular, $\int_0^\infty\rho_\xi\dpsi\le3$ and $|\rho_\xi'|\le\rho_\xi$. The first summand in $\rho_\xi$ gives a uniform lower bound on $[h,2h]$. The second one allows us to estimate $W$ on any interval $[\xi,\xi+1]$ with the same constant. The factor $\psi^{-\gamma}$ will be used when we return to the original variables. In fact, the difference of the two inverse maps involves the integral of $|W|\psi^{-3/2}$ near the wall, which is borderline for the unweighted Hardy inequality.

Suppressing the dependence on $\xi,\gamma$, we define
\begin{equation}\label{energydef}
 \begin{aligned}
 &H_\sigma=\frac{z_\sigma^2(q+2r)}3,\qquad
 e_\sigma=b_\gamma H_\sigma+\frac12 m_\xi z_\sigma^2,\\
 &E_\sigma(x)=\int_0^\infty e_\sigma\dpsi,\qquad
 D_\sigma(x)=\int_0^{2h}\psi^{-\gamma}|\dpv W_\sigma|^2\dpsi .
 \end{aligned}
\end{equation}

\begin{lemma}\label{energyid}
Assume \eqref{both} on $G_\sigma$ for $s<x<t$. Then $E_\sigma$ is absolutely continuous on $[s,t]$ and for almost every $x\in(s,t)$,
\begin{align}
 \frac{d}{dx}E_\sigma+\int_0^\infty B_0\dpv T_\sigma\dpsi
 &=\int_0^\infty v_0\left(b_\gamma'H_\sigma+\tfrac12m_\xi'z_\sigma^2\right)\dpsi
   +\int_0^\infty b_\gamma z_\sigma^2\D r\dpsi\notag\\
 &\quad+\int_0^\infty\left(-\frac{Fz}{qr}+\frac Rr\right)T_\sigma\dpsi .
 \label{id}
\end{align}
\end{lemma}
\begin{proof}
Put $g=-Fz/(qr)+R/r$. Regarding $H_\sigma$ as a function of $z$ and $r$, we have
\[
 H_\sigma=z_\sigma^2(z+3r)/3,\qquad
 \partial_z H_\sigma=W_\sigma,\qquad \partial_rH_\sigma=z_\sigma^2 .
\]
Applying Lemma~\ref{chainlemma} with the flux $B_0/c$ and Remark~\ref{truncchain} to \eqref{diffeq}, we get
\begin{align}
 \D H_\sigma-\dpv(B_0W_\sigma)+B_0\dpv W_\sigma
 &=z_\sigma^2\D r+gW_\sigma,\label{Hloc}\\
 \tfrac12\D z_\sigma^2-\dpv(B_0z_\sigma)+B_0\dpv z_\sigma
 &=gz_\sigma .\label{Zloc}
\end{align}
Here \eqref{Hloc} is taken only on $0<\psi<r_0$. On compact subsets of the interior, $q,r$ have positive lower bounds and $\dpv q=p/(2q)$, $\dpv r=\pb/(2r)$ are bounded. Multiplying \eqref{Hloc} by $b_\gamma$ and \eqref{Zloc} by $m_\xi$, we have
\begin{align}
 \D e_\sigma-\dpv(B_0T_\sigma)+B_0\dpv T_\sigma
 &=v_0\left(b_\gamma'H_\sigma+\tfrac12m_\xi'z_\sigma^2\right)
   +b_\gamma z_\sigma^2\D r+gT_\sigma .\label{locale}
\end{align}

Take a smooth nonincreasing $\chi$ on $\R$, equal to one on $(-\infty,1]$ and zero on $[2,+\infty)$. Multiply \eqref{locale} by
$\zeta(\psi)=(1-\chi(\psi/\epsilon))\chi(\psi/N)$, where $0<2\epsilon<h<2h<N$. Integration in $\psi$ gives \eqref{id} in distributions in $x$ with $\zeta$ inserted in all integrals and an additional term
\[
 \int_0^\infty\zeta'(v_0 e_\sigma-B_0T_\sigma)\dpsi
\]
on the right. To let $\epsilon\to0$ and $N\to+\infty$, observe first that for $0<\psi<h$,
\begin{align*}
 |T_\sigma|&\le C\psi^{1-\gamma},\qquad
 |\dpv T_\sigma|\le C\psi^{-\gamma},\qquad
 |e_\sigma|\le C\psi^{3/2-\gamma},\\
 |b_\gamma'H_\sigma|+|gT_\sigma|&\le C\psi^{1/2-\gamma},\qquad
 b_\gamma z_\sigma^2|\D r|\le C\psi^{1-\gamma}|\D r|.
\end{align*}
The last bound is integrable by \eqref{weakref}. On $\psi\ge2h$ we have
\[
 |e_\sigma|+|T_\sigma|+|\dpv T_\sigma|+|gT_\sigma|+|m_\xi'z_\sigma^2|
 \le C\rho_\xi
\]
by \eqref{both} and $\dpv z_\sigma=0$ almost everywhere outside $G_\sigma$. All terms are integrable on the transition interval. Since $B_0$ is bounded, the additional term is bounded by
\[
 C\epsilon^{1-\gamma}+\frac CN\int_N^{2N}\rho_\xi\dpsi\longrightarrow0.
\]
Dominated convergence now gives \eqref{id}. The right hand side and the flux integral belong to $L^1(s,t)$ and $E_\sigma$ is continuous up to both endpoints by the same bounds. This proves the lemma.
\end{proof}

\subsection{Uniform weighted estimates}

\begin{proposition}\label{energyest}
There exist $\gamma_0\in(0,1/2)$ and $\lambda>0$ such that under the assumptions of Lemma~\ref{energyid}, for $0\le\gamma\le\gamma_0$ and almost every $x\in(s,t)$,
\begin{align}
 E_\sigma'+\lambda D_\sigma+\lambda\int_0^\infty\rho_\xi|\dpv W_\sigma|^{n+1}\dpsi
 &\le C(1+M^2)E_\sigma+C\eta^2
     +\int_0^\infty\frac Rr T_\sigma\dpsi,\label{energyresult}\\
 \left|\int_0^\infty\frac Rr T_\sigma\dpsi\right|
 &\le C H(x)\sqrt{E_\sigma} .\label{force}
\end{align}
All constants are independent of $\xi,s,t$ provided the bounds in \eqref{both} are fixed.
\end{proposition}
\begin{proof}
\noindent\textit{Step 1. The constitutive law.}
Let $B_1\ge1$ be a common upper bound for $|p|,|\pb|,\kappa$. Clearly $0\le a\le a^*$ for some constant $a^*$. For $0<\psi<2h$ and $0\le\theta\le\kappa/(4B_1)$, we have
$\pb+\theta(p-\pb)\ge\kappa-2B_1\theta\ge\kappa/2$. Thus
\begin{equation}\label{elliptic}
 a\ge \frac{cn\kappa}{4B_1}\left(\frac\kappa2\right)^{n-1}\ge a_*>0
 \qquad(0<\psi<2h)
\end{equation}
uniformly in the indicated parameter ranges. The lower bound in \eqref{elliptic} holds for either sign of $p$. On the full half-line we have
\begin{equation}\label{compflux}
 a\ge c_1(|p|+|\pb|)^{n-1},\qquad
 |J|^2\le C\eta^2 a .
\end{equation}
Indeed, for the first inequality we normalize $|p|+|\pb|=1$. The integral in \eqref{constitutive} is positive and continuous on this compact set including the allowed range of $n$. Homogeneity gives the desired result. To prove the second inequality, set $u_*=|\pb|$. For $0<u_*\le1$, differentiating $\nu(u_*/2)^n$ with respect to its two parameters yields
\[
 |J|\le C\eta\,u_*^{\min\{n,\bar n\}}(1+|\log u_*|).
\]
Since $2\min\{n,\bar n\}-(n-1)\ge n>1$ when $|n-\bar n|\le1/2$, the first estimate gives the second. For $1\le u_*\le B_1$ the assertion is immediate, while $J=0$ at $u_*=0$. This estimate requires no shear lower bound at infinity.

\smallskip
\noindent\textit{Step 2. The weighted diffusion.}
It follows from \eqref{both} that
\begin{align}
 e_\sigma&\sim\psi^{-\gamma-1/2}W_\sigma^2,\quad 0<\psi\le2h,\label{enear}\\
 e_\sigma&\sim\rho_\xi W_\sigma^2\sim \rho_\xi z_\sigma^2,\quad \psi\ge h.\label{efar}
\end{align}
Indeed, $H_\sigma=W_\sigma^2(q+2r)/(3S^2)$ and $\rho_\xi\ge e^{-2h}$ in $[h,2h]$. We also have $L=\psi^{-\gamma}$ on $(0,h)$, while on $G_\sigma\cap\{\psi\ge h\}$,
\begin{equation}\label{weight}
 L\sim\rho_\xi,\qquad
 |\dpv L|=\left|b_\gamma'+\frac{m_\xi'}S-\frac{m_\xi\dpv S}{S^2}\right|\le C\rho_\xi.
\end{equation}
For any $0<d_0\le2h$, integration by parts using $W_\sigma=O(\psi)$ gives
\begin{align}
 \int_0^{d_0}\frac{W_\sigma^2}{\psi^{2+\gamma}}\dpsi
 &=-\frac{W_\sigma^2(x,d_0)}{(1+\gamma)d_0^{1+\gamma}}
   +\frac2{1+\gamma}\int_0^{d_0}
       \frac{W_\sigma\dpv W_\sigma}{\psi^{1+\gamma}}\dpsi\notag\\
 &\le\frac4{(1+\gamma)^2}
       \int_0^{d_0}\psi^{-\gamma}|\dpv W_\sigma|^2\dpsi .\label{Hardy}
\end{align}
Here we used the Cauchy--Schwarz inequality in the last step.

Set $\mathcal A_\sigma=\int_0^\infty aL|\dpv W_\sigma|^2\dpsi$. All estimates involving derivatives of the truncated functions can be restricted to $G_\sigma$. We have
\begin{align*}
 \int_0^\infty B_0\dpv T_\sigma\dpsi
 &=\mathcal A_\sigma+\int_0^\infty a(\dpv L)W_\sigma\dpv W_\sigma\dpsi
         +\int_0^\infty J\dpv T_\sigma\dpsi .
\end{align*}
On $(0,h)$, the absolute value of the middle integral is at most
\[
 \frac{2\gamma a^*}{1+\gamma}\int_0^h\psi^{-\gamma}|\dpv W_\sigma|^2\dpsi
 \le \tfrac18\mathcal A_\sigma
\]
by \eqref{Hardy}, where we take
\[
             \gamma_0=\min\{1/4,\,a_*/(16a^*)\}.
\]
The constants $a_*,a^*$ use only the reference shear bound, the upper bounds for $|p|,|\pb|$ and the parameter ranges. In particular, $\gamma_0$ is independent of $\xi$ and of any positive lower bound for $w$. On $\psi\ge h$, \eqref{weight} and Young's inequality bound the remaining part of the middle integral by $\mathcal A_\sigma/8+CE_\sigma$. Moreover,
\begin{align*}
 \int_{G_\sigma(x)}\frac{a}{L}|\dpv T_\sigma|^2\dpsi
 &\le 2\mathcal A_\sigma
    +2\int_{G_\sigma(x)}\frac{a|\dpv L|^2}L W_\sigma^2\dpsi
 \le C(\mathcal A_\sigma+E_\sigma).
\end{align*}
Here $G_\sigma(x)$ is the section at $x$. We used \eqref{Hardy} and \eqref{elliptic} for the term with $|\dpv L|^2/L=\gamma^2\psi^{-\gamma-2}$ near zero. On $G_\sigma(x)$ we use $|J|\le C\eta\sqrt a$ directly, including where $a=0$. By Cauchy--Schwarz and $\int_{G_\sigma(x)} L\dpsi\le C$, we conclude
\[
 \left|\int_0^\infty J\dpv T_\sigma\dpsi\right|
 \le C\eta(\mathcal A_\sigma+E_\sigma)^{1/2}
 \le\tfrac14\mathcal A_\sigma+C\eta^2+CE_\sigma .
\]
We now retain both dissipative terms. On $G_\sigma(x)\cap[h,2h]$ we have $L\sim\rho_\xi$ and $\rho_\xi\ge e^{-2h}$ by \eqref{weight}. Thus $L\ge C_h^{-1}\psi^{-\gamma}$ on $G_\sigma(x)\cap(0,2h)$, while $L\ge C_h^{-1}\rho_\xi$ on all of $G_\sigma(x)$. Since $\dpv W_\sigma=\one_{G_\sigma}(p-\pb)$ almost everywhere, \eqref{elliptic} and \eqref{compflux} give, respectively,
\[
 \mathcal A_\sigma\ge\lambda_1D_\sigma,\qquad
 \mathcal A_\sigma\ge\lambda_2\int_0^\infty
                  \rho_\xi|\dpv W_\sigma|^{n+1}\dpsi ,
\]
where $\lambda_1,\lambda_2>0$ are independent of $\xi$. For the second bound we used $|p-\pb|\le|p|+|\pb|$. Applying each bound to one quarter of $\mathcal A_\sigma$ and taking $\lambda=\min\{\lambda_1/8,\lambda_2/4\}$, we obtain
\begin{align}
 \int_0^\infty B_0\dpv T_\sigma\dpsi
 &\ge\tfrac12\mathcal A_\sigma-CE_\sigma-C\eta^2\notag\\
 &\ge 2\lambda D_\sigma
   +\lambda\int_0^\infty\rho_\xi|\dpv W_\sigma|^{n+1}\dpsi-CE_\sigma-C\eta^2 .
 \label{diffest}
\end{align}

\smallskip
\noindent\textit{Step 3. The singular terms.}
The integral of $|v_0|(|b_\gamma'|H_\sigma+|m_\xi'|z_\sigma^2/2)$ on $\psi\ge h$ and that of $|FzT_\sigma|/(qr)$ on $\psi\ge2h$ are bounded by $CE_\sigma$ by \eqref{efar}. For the remaining terms we use $zT_\sigma=LW_\sigma^2/S$ and \eqref{weakref}. Their absolute values are bounded in sum by
\begin{equation}\label{potential}
 C\int_0^{2h}\psi^{-\gamma}\left(
 \frac{W_\sigma^2}{\psi^{3/2}}+M\frac{W_\sigma^2}{\psi^{5/4}}+
       f\frac{W_\sigma^2}{\psi}\right)\dpsi .
\end{equation}
This includes the derivative of the singular weight, since
$|b_\gamma'|H_\sigma\le C W_\sigma^2\psi^{-\gamma-3/2}$ on $(0,h)$. By \eqref{Hardy} and \eqref{enear},
\begin{align}
 \int_0^{2h}\psi^{-\gamma-3/2}W_\sigma^2\dpsi
 &\le\left(\int_0^{2h}\psi^{-\gamma-2}W_\sigma^2\dpsi\right)^{2/3}
 \left(\int_0^{2h}\psi^{-\gamma-1/2}W_\sigma^2\dpsi\right)^{1/3}\notag\\
 &\le C D_\sigma^{2/3} E_\sigma^{1/3} .\label{interpolate}
\end{align}
The same interpolation with exponents $1/2,1/2$ bounds the second term of \eqref{potential} by $CM\sqrt{D_\sigma E_\sigma}$. For the third one, by the fundamental theorem of calculus and Cauchy--Schwarz we have
\[
 \sup_{0<\psi<2h}\frac{W_\sigma^2}{\psi^{1+\gamma}}\le\frac{D_\sigma}{1+\gamma}.
\]
It follows from \eqref{weakref} and \eqref{enear} that
\begin{align*}
 \int_0^{2h} f\frac{W_\sigma^2}{\psi^{1+\gamma}}\dpsi
 &\le \left(\int_0^{2h}\frac{f^2}{\sqrt\psi}\dpsi\right)^{1/2}
       \left(\int_0^{2h}\frac{W_\sigma^4}{\psi^{3/2+2\gamma}}\dpsi\right)^{1/2}
 \le CM\sqrt{D_\sigma E_\sigma}.
\end{align*}
Hence \eqref{potential} is bounded by $\lambda D_\sigma+C(1+M^2)E_\sigma$. Inserting these bounds and \eqref{diffest} into \eqref{id} proves \eqref{energyresult}. To verify \eqref{force}, note that $|R|\le CH$. It follows from \eqref{both} that
\begin{align*}
 \int_0^\infty \frac{|T_\sigma|}r\dpsi
 &\le C\int_0^{2h}\psi^{-\gamma-1/2}|W_\sigma|\dpsi
       +C\int_h^\infty \rho_\xi|z_\sigma|\dpsi\\
 &\le C\sqrt{E_\sigma}\left[
     \left(\int_0^{2h}\psi^{-\gamma-1/2}\dpsi\right)^{1/2}
     +\left(\int_h^\infty\rho_\xi\dpsi\right)^{1/2}\right]\le C\sqrt{E_\sigma}.
\end{align*}
Here we used $\gamma_0<1/2$. This proves Proposition~\ref{energyest}.
\end{proof}

\begin{proof}[Proof of Theorem~\ref{cp}]
Take $\gamma=0$, $\xi=0$ and $\eta=0$. For the two respective signs in \eqref{order}, $RT_\sigma\le0$. Whenever \eqref{both} holds on $G_\sigma$, Proposition~\ref{energyest} and Gronwall's inequality give
\begin{equation}\label{propagate}
 E_\sigma(t)\le E_\sigma(s)\exp\left(C\int_s^t(1+M^2)\dx\right).
\end{equation}
If $w(0,\cdot)\le\wb(0,\cdot)$ and $R\le0$, take $s=0$ and $\sigma=+$. The lower bound in \eqref{both} is automatic on $G_+$. Since $E_+(0)=0$, we get $w\le\wb$ by continuity.

If $w(0,\cdot)\ge\wb(0,\cdot)$ and $R\ge0$, take $\sigma=-$. Proposition~\ref{lower} gives \eqref{both} on a first interval of length at most $\tau$, with $h,\tau$ determined by \eqref{ref1} and the coefficients of $w$. By \eqref{propagate}, $E_-(t)=0$ there. If $\tau<X$, then
\[
 w(\tau,\psi)\ge\wb(\tau,\psi)\ge k\min\{\psi,r_0\}.
\]
Thus Proposition~\ref{lower} applies again with the same constants. Repeating this argument a finite number of times and passing to the endpoint by continuity proves the second assertion.
\end{proof}

\subsection{Uniqueness in the original variables}

\begin{corollary}\label{physicalreference}
Let $(\ub,\vb)$ be a weak solution in Definition~\ref{physicalclass}. Assume that for every $0<X_1<X$ there exist $b,K>0$ such that
\[
 \partial_y\ub\ge K,\qquad \partial_x\ub\in L^2
 \quad\text{on the strip }(0,X_1)\times(0,b).
\]
Then every weak solution in Definition~\ref{physicalclass} with the same data coincides with $(\ub,\vb)$ on their common interval of existence.
\end{corollary}
\begin{proof}
Fix $X_1<X$ in the common interval. Uniform matching and the positive minimum of $\bar U$ bound $\ub$ away from zero for all sufficiently large $y$, uniformly for $0\le x\le X_1$. Positivity and continuity give the remaining lower bound on each compact rectangle $[0,X_1]\times[b,L]$. Thus \eqref{physicalref} holds with $X_1$ in place of $X$. Apply Proposition~\ref{vmprop} and Lemma~\ref{reference} on this interval. At the inlet,
\[
 w\left(0,\int_0^y u_0(\eta)\dd\eta\right)=u_0^2(y)
 =\wb\left(0,\int_0^y u_0(\eta)\dd\eta\right).
\]
The integral maps $[0,\infty)$ onto itself. Hence the inlet traces agree. Since $R=0$, both implications in \eqref{order} apply with the same reference $\wb$ on every shorter interval. This gives $w=\wb$, and \eqref{recover} gives $u=\ub$ everywhere and $v=\vb$ almost everywhere. The assertion follows by varying $X_1$ and using continuity of the tangential velocities.
\end{proof}

\begin{proof}[Proof of Theorem~\ref{main}]
Under {\rm(H)}, take the solution $(\ub,\vb)$ furnished by the existence part of \cite[Theorem~8.4.13, pp.~443--444]{OS}. The integral identity stated there applies in particular to the test functions of \eqref{physicalweak}. The construction by inversion in \cite[(8.4.4), pp.~419, 443]{OS} gives $\partial_y\overline\Psi=\ub$ and $\partial_x\overline\Psi=v_0-\vb$. Commuting distributional derivatives yields $\partial_x\ub+\partial_y\vb=0$. The wall trace and the uniform matching at infinity are part of that theorem.

For some $b,K>0$ the same result gives $\partial_y\ub\ge K$ for $0<y<b$, a bounded $\partial_y\ub$ throughout $D_X$, and square integrability of $\partial_x\ub,\vb$ on every finite subdomain of $D_X$. In particular, for $0<X_1<X$ and $0<L<\infty$, we may take the bounded rectangle $(0,X_1)\times(0,L)$, including the choice $L=b$. Thus $(\ub,\vb)$ satisfies Definition~\ref{physicalclass} and the hypotheses of Corollary~\ref{physicalreference}. Each of the two weak solutions coincides with this reference. Under \eqref{global} the cited existence theorem applies for every prescribed finite $X$. This proves Theorem~\ref{main}.
\end{proof}

\begin{example}\label{example}
We give an example of initial data for which Theorem~\ref{main} applies and \eqref{finite} fails. Let $\eta=1$ or $-1$, $v_0=0$ and $U(x)=1+\eta x$. For $\eta=-1$ we restrict the data to $0\le x\le1/2$. Take $a=1/8$ and $0<2d<\min\{1/2,\nu a^n/16\}$. Set
\[
 g_\eta(y)=\int_0^y (a^n-\eta s/\nu)^{1/n}\dd s,\quad 0\le y\le2d,
 \qquad k_0(y)=1-(1+y)^{-1/2}.
\]
Let $\vartheta$ be a smooth nondecreasing function equal to zero for $y\le d$ and one for $y\ge2d$. Define
\[
 u_0(y)=
 \begin{cases}
 (1-\vartheta(y))g_\eta(y)+\vartheta(y)k_0(y),&0\le y\le2d,\\
 k_0(y),&y>2d.
 \end{cases}
\]
By direct calculation, $0<g_\eta'(y)\le17/128<k_0'(y)$ for $0\le y\le2d$. Therefore $u_0'(y)>0$ and $u_0'(0)=a$. The regularity in {\rm H2} is immediate. Moreover, for $0\le y\le d$,
\[
 \nu n|u_0'|^{n-1}u_0''+U(0)U'(0)
   =\nu\partial_y(a^n-\eta y/\nu)+\eta=0 .
\]
Thus the condition {\rm(H)} is satisfied for both choices of $\eta$, while
\[
       \int_{2d}^{+\infty}|u_0(y)-U(0)|^2\dy
       =\int_{2d}^{+\infty}\frac{\dy}{1+y}=+\infty .
\]
The weak solution is unique for some $X>0$ when $\eta=-1$ and for any finite $X$ when $\eta=1$. To obtain a non-monotone initial profile, take $\zeta\in C_c^\infty(0,1)$ with $\zeta'(1/2)=-1$ and replace $u_0(y)$ by $u_0(y)+\delta\zeta(y-R)$. Choosing $\delta>0$ small and then $R$ sufficiently large, we see that the new profile is positive for $y>0$ and has negative derivative at $y=R+1/2$. Neither the compatibility condition nor the tail is changed.
\end{example}
\begin{remark}\label{inletcompat}
Writing $\Psi_0(y)=\int_0^y u_0(s)\dd s$, one has
\[
 \dpv w_0(\Psi_0(y))=2u_0'(y),\qquad
 \sqrt{w_0(\Psi_0(y))}\,\partial_\psi^2w_0(\Psi_0(y))=2u_0''(y).
\]
Thus $w_0(\psi)\sim\psi$ near zero. The expression in \cite[(8.4.10)]{OS} is twice the left hand side of \eqref{compatibility} at $y=\Psi_0^{-1}(\psi)$. Since $\Psi_0(y)\sim y^2$, we have
\[
 \mu(\psi)=\frac{\nu n}{2^{n-1}}\sqrt{w_0}\,|\dpv w_0|^{n-1}\partial_\psi^2w_0
       -v_0(0)\dpv w_0+2U(0)U'(0)=O(\psi).
\]
In Example~\ref{example}, $u_0''(0)=-\eta a^{1-n}/(n\nu)\ne0$, so
$|\partial_\psi^2 w_0|\sim\psi^{-1/2}$ as $\psi\to0$. Thus {\rm(H)} controls $\sqrt{w_0}\,w_0''$ but need not bound $w_0''$ itself. Neither the statement of \cite[Theorem~8.4.13]{OS} nor the comparison argument above requires this additional bound.
\end{remark}

\section{Stability and wall shear stress}\label{stabsec}

\subsection{Continuation of the lower bound}

Throughout this section we fix $0<\gamma\le\gamma_0$ as in Proposition~\ref{energyest}. Constants in intermediate estimates may depend on this choice. The two summands in $\rho_\xi$ in \eqref{weights} have different purposes. The translated part is used only to preserve a lower bound on the whole half-line. Once this is established, the estimate with $\xi=0$ gives the rate of continuous dependence in the original variables.

For $\xi\ge0$ and a function $V$ of $\psi$ put
\begin{equation}\label{normdef}
 \mathcal N_\xi(V)^2=\int_0^\infty
   \frac{\rho_\xi(\psi)|V(\psi)|^2}{\min\{\psi,1\}^{1/2+\gamma}}\dpsi,\qquad
 d_\xi=\mathcal N_\xi(W(0,\cdot))+\|H\|_{L^1(0,X)}+\eta .
\end{equation}
Notice that $\sup_\xi\mathcal N_\xi(V)\le C\|V\|_\infty$. On any interval where \eqref{both} holds for both signs,
\begin{equation}\label{normequiv}
 \mathcal N_\xi(W(x,\cdot))^2\sim E_+(x)+E_-(x)
\end{equation}
by \eqref{enear}--\eqref{efar}, with constants uniform in $\xi$.

\begin{proposition}\label{transstable}
Under the assumptions of Section~\ref{energy} on the two solutions and the reference bounds \eqref{ref1}--\eqref{weakref}, suppose in addition that
\begin{equation}\label{inletfloor}
 w(0,\psi)\ge k\min\{\psi,r_0\},\qquad \psi\ge0 .
\end{equation}
One may decrease $k$ and $r_0$ in the reference bounds. There exist $h,\delta_*>0$ such that if $\sup_{\xi\ge0}d_\xi\le\delta_*$, then
\begin{equation}\label{propfloor}
 w(x,\psi)\ge\frac{k}{32}\min\{\psi,h\},\qquad 0\le x\le X,\quad\psi\ge0 .
\end{equation}
Moreover, for each $\xi\ge0$ we have
\begin{align}
 &\sup_{0\le x\le X}\mathcal N_\xi(W(x,\cdot))^2
 +\int_0^X\!\int_0^{2h}\psi^{-\gamma}|\dpv W|^2\dpsi\dx\notag\\
 &\hspace{22mm}+\int_0^X\!\int_0^\infty\rho_\xi|\dpv W|^{n+1}\dpsi\dx\le C d_\xi^2 .
 \label{uniformenergy}
\end{align}
The constants can be chosen uniformly under the bounds stated in Section~\ref{energy} and the common inlet bound \eqref{inletfloor}. In particular, they are independent of any lower bound for $w$ at positive $x$.
\end{proposition}
\begin{proof}
\noindent\textit{Step 1. An estimate as long as the lower bound holds.}
Take $h,\tau$ from Proposition~\ref{lower} with $s=0$. We can choose them uniformly by taking the constants in \eqref{constants} and \eqref{tau} over the given compact parameter ranges. For $b_*=kh/8$, suppose that
\begin{equation}\label{bootstrap}
 w(x,\psi)\ge b_*\qquad (0\le x\le T,\ \psi\ge h)
\end{equation}
for some $0<T\le X$. Proposition~\ref{lower} gives this for $T=\min\{\tau,X\}$. For any such $T$, the second step of its proof applies on the whole interval $[0,T]$. Indeed, the function $b_\ell$ in \eqref{wallsub} lies below the inlet by \eqref{inletfloor}, vanishes at $\ell$ and is strictly less than $b_*$ at $h$. Comparing on $[\ell,h]$ and letting $\ell\to0$, we get $w\ge k\psi/32$ for $0\le\psi\le h$. If $T=X$, we make the comparison on shorter intervals and use continuity. Thus \eqref{both} holds with constants independent of $T$.

With $E=E_++E_-$ and $D=D_++D_-$, Proposition~\ref{energyest} yields
\begin{align}
 E'+\lambda D+\lambda\int_0^\infty\rho_\xi|\dpv W|^{n+1}\dpsi
 \le C(1+M^2)E+C\eta^2+CH\sqrt E .\label{joint}
\end{align}
In adding the two diffusion integrals we used $\dpv W=0$ almost everywhere on $\{W=0\}$. Multiply \eqref{joint} by $\exp(-C\int_0^x(1+M^2)\dd s)$ and integrate. Since $M\in L^2(0,X)$, we obtain for $0<t\le T$,
\begin{align*}
 &\sup_{0\le x\le t}E(x)+\int_0^t D\dx+
   \int_0^t\!\int_0^\infty\rho_\xi|\dpv W|^{n+1}\dpsi\dx\\
 &\qquad\le C\big(E(0)+X\eta^2\big)
    +C\|H\|_{L^1(0,t)}\sup_{0\le x\le t}\sqrt{E(x)}.
\end{align*}
At $X$ the estimate follows by taking a limit from the left. Absorbing half of the supremum on the left and using \eqref{normequiv} proves \eqref{uniformenergy} up to $T$. For fixed uniform bounds, the differences of the pressure gradients and of the wall velocities enter only through their $L^1$ norms.

\smallskip
\noindent\textit{Step 2. Improvement away from the wall.}
For every $\xi\ge h$ the weight $\rho_\xi$ is bounded below on $[\xi,\xi+1]$ by $e^{-\sqrt2}$. Hence
\[
 \sup_{0\le x\le T}\int_\xi^{\xi+1}|W(x,\psi)|^2\dpsi
 \le C d_\xi^2 .
\]
All the sections of $W$ have a common Lipschitz bound $B_2\ge1$ in $\psi$. This holds first for almost every $x$ and then for all $x$ by continuity. If $A_0=|W(x,\xi)|$, then $|W(x,\psi)|\ge A_0/2$ on the interval starting at $\xi$ of length $\min\{1,A_0/(2B_2)\}$. Consequently, for $\delta_*\le1$,
\begin{equation}\label{improve}
 \sup_{0\le x\le T,\ \psi\ge h}|W(x,\psi)|
 \le C\left(\sup_{\xi\ge h} d_\xi\right)^{2/3}\le kh/2
\end{equation}
by choosing $\delta_*$ sufficiently small. In view of \eqref{ref1}, $w\ge kh/2=4b_*$ on the set in \eqref{bootstrap}.

\smallskip
\noindent\textit{Step 3. Continuation.}
Let $T_*$ be the supremum of all $T$ for which \eqref{bootstrap} holds. By continuity at each fixed $\psi$ it holds up to $T_*$ and Step 2 gives the improved bound there. If $T_*<X$, take $\ell_0=\min\{h/2,b_*/(1+\|p\|_\infty)\}$. Then for every $\xi\ge h$,
\[
 w(T_*,\psi)\ge3b_*,\qquad |\psi-\xi|\le \ell_0 .
\]
Use the first subsolution in the proof of Proposition~\ref{lower}, with center $\xi$, radius $\ell_0$, height $2b_*$ and starting section $T_*$. The choice of $\Lambda$ in \eqref{tau} with these constants gives
\[
 w(x,\xi)\ge 2b_*-\Lambda(x-T_*)\ge b_*
 \quad\text{for }T_*\le x\le\min\{T_*+b_*/\Lambda,X\}.
\]
The extension length is independent of $\xi$, which contradicts the definition of $T_*$. Thus $T_*=X$. This proves \eqref{propfloor} and \eqref{uniformenergy}.
\end{proof}

\begin{remark}
The smallness condition in Proposition~\ref{transstable} is imposed on the data of solutions already defined on a common interval. The argument continues a lower estimate for $w$. The existence interval itself is unchanged.
\end{remark}

\subsection{Estimates at the same physical height}

We now assume the hypotheses of Theorem~\ref{stable}. Write $\Psi,\overline\Psi$ and $Y,\overline Y$ for the stream functions and their inverses. Enlarge $B$ if necessary so that $B\ge\|\ub\|_\infty$. This introduces only a dependence on the fixed reference solution. By Lemma~\ref{reference}, \eqref{physicalref} gives \eqref{ref1}--\eqref{weakref} uniformly on shorter intervals. By taking $d$ small we confine $n,\nu$ to fixed compact subintervals of $(1,\infty)$ and $(0,\infty)$, respectively, with $|n-\bar n|\le1/2$. We verify the remaining hypotheses of Proposition~\ref{transstable} with bounds independent of the endpoint.

\begin{lemma}\label{inlet}
Under \eqref{family}, \eqref{inletfloor} holds with uniform $k,r_0>0$. Moreover, for fixed reference data,
\begin{equation}\label{initialsmall}
 d_0\le C d,\qquad \sup_{\xi\ge0} d_\xi\longrightarrow0\quad\text{as }d\to0 ,
\end{equation}
where $d_0$ denotes \eqref{normdef} with $\xi=0$.
\end{lemma}
\begin{proof}
For $0\le y\le1$ we have $my\le u_0(y)\le By$ and
$my^2/2\le\Psi(0,y)\le By^2/2$. For $y\ge1$, $u_0(y)\ge m$. These inequalities yield \eqref{inletfloor}, after decreasing $k,r_0$ if necessary, and $Y(0,\psi)\le C(1+\psi)$. Since $\wb(0,\cdot)$ is Lipschitz, we have
\begin{align*}
 |W(0,\Psi(0,y))|
 &\le |u_0^2(y)-\bar u_0^2(y)|
    +\|\pb\|_\infty|\Psi(0,y)-\overline\Psi(0,y)|\\
 &\le C(1+y)\|u_0-\bar u_0\|_\infty .
\end{align*}
Using $\rho_0\le2e^{-\psi}$ and $\gamma<1/2$ in \eqref{normdef}, we obtain the first estimate in \eqref{initialsmall}.

For the translated weights we need only convergence. For $\psi\ge N$, the two inverse heights are at least $N/B$. Hence
\[
 |q(0,\psi)-r(0,\psi)|\le d+2\sup_{y\ge N/B}|\bar u_0(y)-\bar U(0)|.
\]
On $[0,N]$ the preceding estimate gives $|W(0,\psi)|\le C(1+N)d$. Combining the two estimates and using $\mathcal N_\xi(W)\le C\|W\|_\infty$ uniformly in $\xi$ gives
\[
 \sup_{\xi\ge0}d_\xi\le C\left((1+N)d+
                 \sup_{y\ge N/B}|\bar u_0(y)-\bar U(0)|\right).
\]
First choose $N$ large using only the reference inlet, then take $d$ small. This proves the second assertion of \eqref{initialsmall}.
\end{proof}

With the parameter ranges and the reference shear bound fixed, we can use the same $\gamma_0$ from Proposition~\ref{energyest} for the whole family. For the proof of Theorem~\ref{stable} we take $\gamma=\gamma_0$. Choose $\delta\le1$ small enough for Proposition~\ref{transstable} to apply. We apply it first on $[0,X_1]$ for each $X_1<X$, bounding the constants by those for $X$, and then let $X_1\uparrow X$. With $\xi=0$, set
\[
 E=E_++E_-,\qquad D=\int_0^{2h}\psi^{-\gamma}|\dpv W|^2\dpsi .
\]
Combining \eqref{uniformenergy} with \eqref{initialsmall}, we obtain
\begin{equation}\label{edcontrol}
 \sup_{0\le x\le X} E(x)+\int_0^X D(x)\dx\le C d^2,\qquad
 q,r\sim\min\{\sqrt\psi,1\}.
\end{equation}
To justify the inverse maps at $x=X$, first note for $x<X$ that $Y(x,\psi)\le C(\sqrt\psi+\psi)$. Taking $\psi=\Psi(x,y)$ gives $\Psi(x,y)\ge c_2\min\{y^2,y\}$, so $u(x,y)\ge c_3\min\{y,1\}$. These estimates extend to $X$ by continuity. The same argument applies to the reference solution. Consequently both inverse maps are continuous on the closed strip and the bounds in \eqref{edcontrol} extend to $X$.

\begin{lemma}\label{invert}
Under \eqref{edcontrol}, for almost every $x$,
\begin{align}
 &\sup_{0\le\psi\le2h}|Y-\overline Y|^2
   +\int_0^\infty e^{-\psi}
        \frac{|q-r|^2+|Y-\overline Y|^2}{q}\dpsi
 \le C(D+E).\label{inverseint}
\end{align}
For each $N\ge1$ and all $x$,
\begin{equation}\label{invpoint}
 \sup_{0\le\psi\le N}(|q-r|+|Y-\overline Y|)
 \le C_N E(x)^{1/(5-2\gamma)}.
\end{equation}
\end{lemma}
\begin{proof}
By \eqref{recover} and $|1/q-1/r|=|W|/(qrS)$, for $\psi\le2h$ we have
\begin{align}
 |Y-\overline Y|
 &\le C\int_0^{2h}\frac{|W(x,a)|}{a^{3/2}}\dd a
 \le C\left(\int_0^{2h}\frac{W^2}{a^{2+\gamma}}\dd a\right)^{1/2}
       \left(\int_0^{2h}a^{\gamma-1}\dd a\right)^{1/2}
 \le C\sqrt D .\label{wallinverse}
\end{align}
This is the only step of this estimate for the inverse map which needs $\gamma>0$. Here we used the weighted Hardy inequality \eqref{Hardy}. Moreover,
\[
 \int_0^{2h}\frac{|q-r|^2}{q}\dpsi
 \le C\int_0^{2h}\frac{W^2}{\psi^{3/2}}\dpsi\le CD .
\]
For $\psi\ge2h$, we have
\[
 |Y-\overline Y|\le C\sqrt D+C\int_{2h}^\psi |z(x,a)|\dd a .
\]
Multiplying by $e^{-\psi/2}$, the last term is a convolution of
$\one_{\{a\ge2h\}} e^{-a/2}|z(x,a)|$ with $\one_{\{a\ge0\}}e^{-a/2}$. Young's convolution inequality and \eqref{efar} yield \eqref{inverseint}.

For \eqref{invpoint} put $Z(s)=z(x,s^2)$ on $[0,\sqrt N]$. For almost every $x$ we have
\[
 \left|\frac{d}{ds}q(x,s^2)\right|=\frac{s|p(x,s^2)|}{q(x,s^2)}\le C_N
       \qquad\text{for a.e. } s\in(0,\sqrt N)
\]
by \eqref{edcontrol}, and likewise for $r$. By continuity the Lipschitz bound for $Z$ holds on every section, with a common constant $K_N\ge1$, and $Z(0)=0$. Since $W=Sz$ and $S(x,s^2)\sim s$ near zero, \eqref{enear} and \eqref{efar} imply
\[
         \int_0^{\sqrt N}s^{2-2\gamma}|Z(s)|^2\dd s\le C_N E(x).
\]
Let $A_1=|Z(s_*)|=\|Z\|_\infty>0$. As $s_*\ge A_1/K_N$, on the interval $[s_*-A_1/(2K_N),s_*]$ we have both $|Z|\ge A_1/2$ and $s\ge A_1/(2K_N)$. Integrating on this interval yields $A_1^{5-2\gamma}\le C_NE(x)$.

For $0<\ell<\sqrt N$, \eqref{recover} and Cauchy--Schwarz give
\begin{align*}
 \sup_{0\le\psi\le N}|Y-\overline Y|
 &\le C_N\int_0^{\sqrt N}|Z(s)|\frac{\dd s}s\\
 &\le C_N\left(\ell+\sqrt{E(x)}
               \left(\int_\ell^{\sqrt N}s^{-4+2\gamma}\dd s\right)^{1/2}\right)\\
 &\le C_N\left(\ell+\sqrt{E(x)}\,\ell^{-3/2+\gamma}\right).
\end{align*}
Here we used $|Z(s)|\le K_Ns$ for $s<\ell$. Taking $\ell=E(x)^{1/(5-2\gamma)}$ proves \eqref{invpoint}. If $E(x)=0$, then $Z=0$ and the inverse maps agree on $[0,N]$. If $\ell\ge\sqrt N$, the assertion follows from the uniform bounds on this interval.
\end{proof}

For $\psi=\Psi(x,y)$, we have
\begin{equation}\label{sameheight}
 |u(x,y)-\ub(x,y)|\le |z(x,\psi)|+
     \|\partial_y\ub\|_\infty|Y(x,\psi)-\overline Y(x,\psi)|.
\end{equation}
Since $\Psi(x,y)\le By$, we can choose $\Lambda=B$ so that $e^{-\Lambda y}\le e^{-\psi}$. Changing variables by $\dy=\dpsi/q$ and integrating \eqref{inverseint} in $x$ gives the velocity estimate in \eqref{physicalgain}. Taking $N=1+BL$ in \eqref{invpoint} and using \eqref{edcontrol}, we get
\[
 \sup_{0\le x\le X,\ 0\le y\le L}|u(x,y)-\ub(x,y)|
       \le C_L d^{\,2/(5-2\gamma_0)}.
\]
Since $d\le1$, this implies \eqref{physicalholder} for all $0<\gamma\le\gamma_0$ with the same $C_L$. Thus no uniform bound as $\gamma\downarrow0$ in \eqref{wallinverse} is needed.

Finally, by \eqref{improve} and \eqref{initialsmall}, $z$ tends to zero uniformly for $\psi\ge h$. Since $Y\le C(1+\psi)$ and $\overline Y\ge\psi/B$, for sufficiently large $y$,
\[
 |u(x,y)-\ub(x,y)|\le\sup_{0\le x\le X,\ \psi\ge h}|z(x,\psi)|
   +2\sup_{\substack{0\le x\le X\\ a\ge(y/C-1)/B}}|\ub(x,a)-\bar U(x)|.
\]
Here $C$ can be enlarged so that $(y/C-1)/B\le y$. The last term tends to zero by the matching condition for the fixed reference solution. Combining this with \eqref{physicalholder} proves the uniform convergence. No rate at infinity has been imposed on the family.

\subsection{The stress at the wall}

For each physical weak solution set $\mathcal T=\nu A(\partial_yu)$. On $I\times(0,L)$ for any $I\Subset(0,X)$ and $L<\infty$, Definition~\ref{physicalclass} implies
\[
 \partial_y\mathcal T=u\partial_xu+v\partial_yu-F\in L^2(I\times(0,L)).
\]
Thus $\mathcal T\in L^2(I;H^1(0,L))$ and the trace $\tau_w=\mathcal T(\cdot,0)$ exists almost everywhere and is bounded by $\nu\|\partial_yu\|_\infty^n$. Moreover, $\partial_yu=A^{-1}(\mathcal T/\nu)$ has a continuous representative in $y$ up to the wall for almost every $x$. The same facts hold for the barred solution.

\begin{corollary}\label{wallorder}
Let two physical weak solutions with the same $\nu,n$ be such that their transforms satisfy Theorem~\ref{cp} on each shorter interval. If $w(0,\cdot)\le\wb(0,\cdot)$ and $R\le0$, then
\begin{equation}\label{orderphys}
 \int_0^y u(x,a)\dd a\le\int_0^y\ub(x,a)\dd a,\qquad
 \tau_w(x)\le\bar\tau_w(x),
\end{equation}
where the first inequality holds everywhere and the second for almost every $x$. The reverse order holds under the second set of assumptions in \eqref{order}.
\end{corollary}
\begin{proof}
For $0\le x<X$, $w\le\wb$ and \eqref{recover} give $Y\ge\overline Y$. Inverting these strictly increasing functions yields $\Psi\le\overline\Psi$ for $x<X$. The latter inequality extends to $x=X$ by continuity, even if the terminal stream function is constant on an interval. For almost every $x$, the preceding trace argument gives
\[
 \lim_{y\downarrow0}\frac{2\Psi(x,y)}{y^2}=\partial_yu(x,0).
\]
Thus the wall shear and hence the stress are ordered. The other case follows in the same way.
\end{proof}

\begin{proof}[Completion of the proof of Theorem~\ref{stable}]
It remains to prove the estimate for the traces. We give the details since taking the trace of $\dpv W$ directly in \eqref{uniformenergy} would not be justified. The main point is to separate the change of the constitutive law before using the sign of the velocity difference.

\smallskip
\noindent\textit{Step 1. Estimate of the change in the flux law.}
On $Q_h=(0,X)\times(0,2h)$ set
\[
 B_*=\mathcal P(p)-\mathcal P(\pb)=a\dpv W,\qquad
 J=\mathcal P(\pb)-\overline{\mathcal P}(\pb).
\]
Then
\begin{equation}\label{localJ}
 \|\dpv J\|_{L^1(Q_h)}+\|J(\cdot,0)\|_{L^\infty(0,X)}\le C\eta .
\end{equation}
In fact, from the reference equation,
\[
 \dpv\overline{\mathcal P}(\pb)=\overline{\D}r-\frac{\bar F}{r}\in L^1(Q_h)
\]
by \eqref{ref1} and \eqref{weakref}. On $[\kappa,B_1]$ the derivative of $\overline{\mathcal P}$ is bounded below by a positive constant, and
\[
 \sup_{\kappa\le a_0\le B_1}
 \left|\frac{\mathcal P'(a_0)}{\overline{\mathcal P}'(a_0)}-1\right|\le C\eta .
\]
This follows by differentiation with respect to the parameters on a compact set separated from zero shear. Apply the one-dimensional chain rule to
$(\mathcal P\circ\overline{\mathcal P}^{-1}-\mathrm{Id})(\overline{\mathcal P}(\pb))$ for almost every $x$. This gives the derivative estimate. The trace estimate follows from \eqref{compflux} and continuity in the normal variable.

\smallskip
\noindent\textit{Step 2. A local inequality.}
By \eqref{diffeq},
\[
 \D z-\dpv B_*=-\frac{Fz}{qr}+\frac Rr+\dpv J .
\]
We claim that, with $\operatorname{sgn}(0)=0$,
\begin{equation}\label{kato}
 \D |z|-\dpv\big(\operatorname{sgn}(z)B_*\big)
 \le G,\qquad
 G=\frac{|F|\,|z|}{qr}+\frac{|R|}{r}+|\dpv J|
 \quad\text{in }\mathcal D'(Q_h).
\end{equation}
To prove this, use $\vartheta_\ell(z)=\theta_\ell(z)-\theta_\ell(-z)$ with $\theta_\ell$ as in \eqref{approx} and apply Lemma~\ref{chainlemma} to its primitive vanishing at zero. On any compact subset of $Q_h$,
\[
 B_*\dpv z=\frac{B_*(p-\pb)}{2q}-\frac{B_*\pb z}{2qr}
 \ge -C_{\loc}|z| .
\]
Consequently, $\vartheta_\ell'(z) B_*\dpv z\ge-C_{\loc}\one_{\{\ell<|z|<2\ell\}}$.
Taking $\ell\to0$ on this compact set proves \eqref{kato}. By \eqref{wallinverse}, including the estimate of the integral of $|W|\psi^{-3/2}$ there, we have
\begin{align}
 \int_0^X\!\int_0^{2h}G\dpsi\dx
 &\le C\int_0^X\left(\int_0^{2h}|W|\psi^{-3/2}\dpsi+H(x)\right)\dx+C\eta
 \notag\\
 &\le C\int_0^X(\sqrt D+H)\dx+C\eta\le Cd .\label{Gcontrol}
\end{align}

\smallskip
\noindent\textit{Step 3. The sign of the boundary flux.}
For almost every $x$ choose the representative $p(x,\psi)=2\partial_yu(x,Y(x,\psi))$ continuous up to $\psi=0$, and similarly for $\pb$. Since
\[
 \lim_{\psi\downarrow0}\frac{W(x,\psi)}{\psi}=p(x,0)-\pb(x,0),
 \qquad \operatorname{sgn}(z)=\operatorname{sgn}(W),
\]
the strict monotonicity of $\mathcal P$ implies
\begin{equation}\label{walllimit}
 \lim_{\psi\downarrow0}\operatorname{sgn}(z)B_*(x,\psi)=|B_*(x,0)|.
\end{equation}
When the two wall shears coincide, $B_*(x,\psi)$ itself tends to zero.

Take $0\le\varphi\le1$ smooth, equal to one for $\psi\le h$ and zero for $\psi\ge3h/2$. For $\epsilon<h/2$, set $\theta^\epsilon(\psi)=1-\chi(\psi/\epsilon)$ with $\chi$ as in Lemma~\ref{energyid}. Integrate \eqref{kato} against $\varphi\theta^\epsilon$ on $s<x<t$, where $0<s<t<X$. We may approximate the indicator of $(s,t)$ by smooth cut-offs because $z$ is continuous on compact sets. The term from $\partial_\psi\theta^\epsilon$ on the left is
\[
 \int_s^t\!\int_0^{2h}(\theta^\epsilon)'
       \big(\operatorname{sgn}(z)B_*-v_0|z|\big)\dpsi\dx
 \longrightarrow\int_s^t |B_*(x,0)|\dx .
\]
Indeed, put $\psi=\epsilon a$. Then $(\theta^\epsilon)'(\psi)\dpsi=-\chi'(a)\dd a$ with $1\le a\le2$ and $\int_1^2(-\chi')\dd a=1$. On this fixed interval \eqref{walllimit} and $z(x,0)=0$ give the limit by dominated convergence. We have already passed to the limit in the sign approximation in the interior. Dropping the nonnegative terminal integral gives
\begin{align}
 \int_s^t |B_*(x,0)|\dx
 &\le \int_0^{2h}|z(s,\psi)|\dpsi+\int_s^t\!\int_0^{2h}G\dpsi\dx\notag\\
 &\quad+C\int_s^t\!\int_h^{2h}(|z|+|B_*|)\dpsi\dx .\label{wallestimate}
\end{align}
By \eqref{enear},
\[
 \int_0^{2h}|z(s,\psi)|\dpsi
 \le C\left(\int_0^{2h}\psi^{-\gamma-1/2}W(s,\psi)^2\dpsi\right)^{1/2}
       \left(\int_0^{2h}\psi^{\gamma-1/2}\dpsi\right)^{1/2}
 \le C\sqrt{E(s)} .
\]
Also $|B_*|\le a^*|\dpv W|$, so the last term of \eqref{wallestimate} is bounded by $C\int_0^X(\sqrt E+\sqrt D)\dx$. Using \eqref{edcontrol} and \eqref{Gcontrol}, we let $s\downarrow0$, $t\uparrow X$ to obtain
\[
 \int_0^X|B_*(x,0)|\dx\le Cd .
\]
At the wall $\tau_w-\bar\tau_w=B_*(x,0)+J(x,0)$. This and \eqref{localJ} give the desired stress bound. Since \eqref{elliptic} extends to the wall by continuity of $p,\pb$ for almost every $x$,
\[
 2a_*|\partial_yu(x,0)-\partial_y\ub(x,0)|\le |B_*(x,0)|.
\]
This proves the estimate for the shear rate and completes the proof.
\end{proof}

\begin{remark}
For $0\le s<t\le X$ the tangential force on a wall segment per unit span is given, up to the choice of normal, by $\int_s^t\tau_w(x)\dx$. Theorem~\ref{stable} controls the change in this quantity uniformly in $s,t$, even if the stress difference changes sign along the segment.
\end{remark}

\begin{example}\label{suction}
The three linear bounds in \eqref{physicalgain} are sharp for the joint data distance \eqref{physicald}. Fix $U>0$ constant, $v_0=-V<0$, $\nu>0$ and $n>1$. Put $\alpha=(n-1)/n$ and
\[
 u_V(y)=U-\left[U^\alpha-\alpha(V/\nu)^{1/n}y\right]_+^{1/\alpha},
 \qquad v_V=-V .
\]
The inlet is $u_V$ itself. Direct differentiation yields
\[
 \nu(\partial_yu_V)^n=V(U-u_V),\qquad \tau_{w,V}=VU .
\]
The flux vanishes continuously at the point where the profile reaches $U$, so the equation also holds across that point. For $V$ in a compact neighborhood of any $\bar V>0$ these solutions satisfy \eqref{physicalref} and \eqref{family} with common constants. Since $1/\alpha>1$, the identity $\partial_Vu_V=y\,\partial_yu_V/(nV)$ holds even at the transition height. Hence $\partial_Vu_V$ is uniformly bounded and has a positive lower bound on any fixed closed interval of positive heights below all transition heights. Since $\partial_yu_V(0)=(VU/\nu)^{1/n}$, we obtain $d\sim|V-\bar V|$ and
\begin{align*}
 \|e^{-\Lambda y/2}(u_V-u_{\bar V})\|_{L^2(D_X)}
   &\ge c_4 |V-\bar V|,\\
 \|\tau_{w,V}-\tau_{w,\bar V}\|_{L^1(0,X)}
   &=XU|V-\bar V|,\\
 \|\partial_yu_V(\cdot,0)-\partial_yu_{\bar V}(\cdot,0)\|_{L^1(0,X)}
   &=X(U/\nu)^{1/n}|V^{1/n}-\bar V^{1/n}|\\
   &\ge c_5|V-\bar V|.
\end{align*}
Here $c_4,c_5>0$ are independent of $V$ near $\bar V$. Thus none of the three terms in \eqref{physicalgain} admits an $o(d)$ bound in general. The suction velocity and the inlet profile vary together in this family. This example concerns the weak solution class of Theorem~\ref{stable}, which does not require {\rm H2} at the transition height.
\end{example}

\section{Sharp \texorpdfstring{$L^1$}{L1} contraction estimates under a favorable pressure gradient}\label{contractsec}

Throughout this section $F=UU'\ge0$. The term $F/(q_1q_2)$ in the difference equation yields a quantitative estimate once we have an upper bound for each $q_i$. We first control the flux at infinity using only the matching condition at the inlet.

\subsection{The flux at infinity and the contraction estimates}

\begin{lemma}\label{flux}
Let $w\in\mathcal W_X$ and $\lim_{\psi\to+\infty}w(0,\psi)=U^2(0)$. For any $0<t<X$, denote $B_R(t)=(0,t)\times(R/2,3R)$. Then
\begin{equation}\label{mean}
 \lim_{R\to+\infty}\frac1R\iint_{B_R(t)}
   \left(|\dpv w|^{n+1}+|\dpv w|^n\right)\dx\dpsi=0 .
\end{equation}
\end{lemma}
\begin{proof}
Define
\[
 \Phi(q,U)=\int_U^q(\xi^2-U^2)\dd\xi
 =\frac{q^3}3-U^2q+\frac{2U^3}3=\frac{(q-U)^2(q+2U)}3.
\]
Since $\partial_q\Phi=w-U^2$ and $\partial_U\Phi=-2U(q-U)$, applying \eqref{chainformula2} to $q$ with $r=U(x)$, we have
\begin{align}
 \D\Phi-c\dpv\big((w-U^2)A(p)\big)+c|p|^{n+1}
  &=F\left(\frac{w-U^2}{q}-2(q-U)\right)\notag\\
  &=-F\frac{(q-U)^2}{q}\le0 .\label{fluxidentity}
\end{align}
Take $0\le\eta\in C_c^\infty((1/4,4))$ such that $\eta=1$ on $[1/2,3]$ and denote $\eta_R(\psi)=\eta(\psi/R)$. For fixed $R$ and $0<b<t<X$, multiplying \eqref{fluxidentity} by $\eta_R$ and integrating by parts, we obtain
\begin{align}
 c\int_b^t\!\int_0^\infty\eta_R |p|^{n+1}\dpsi\dx
 &\le\int_0^\infty\eta_R\Phi(q(b,\psi),U(b))\dpsi\notag\\
 &\quad+\int_b^t\!\int_0^\infty\eta_R'
   \big(v_0\Phi-c(w-U^2)A(p)\big)\dpsi\dx .\label{fluxbound}
\end{align}
Here the nonnegative integral of $\eta_R\Phi$ at $x=t$ has been omitted. We may use the traces at $b$ and $t$ since $q$ is continuous on the support of the cut-off. The last term in \eqref{fluxbound} is bounded by $C t\|\eta'\|_{L^1}$ uniformly in $R$ and $b$. Letting $b\to0$ first, we get
\[
 \frac cR\iint_{B_R(t)}|p|^{n+1}\dx\dpsi
 \le\int_{1/4}^4\eta(\xi)\Phi(q(0,R\xi),U(0))\dd\xi+\frac{C t}R
 \longrightarrow0
\]
as $R\to+\infty$, by the matching of the initial data and the dominated convergence theorem. Finally, H\"older's inequality yields
\[
 \frac1R\iint_{B_R(t)}|p|^n\dx\dpsi
 \le \left(\frac{5t}{2}\right)^{1/(n+1)}
 \left(\frac1R\iint_{B_R(t)}|p|^{n+1}\dx\dpsi\right)^{n/(n+1)} .
\]
Thus we complete the proof of Lemma~\ref{flux}.
\end{proof}

Let $\chi$ be the nonincreasing cut-off used in the proof of Lemma~\ref{energyid}. Put
\[
 V_0(x)=\int_0^x v_0(a)\dd a,\qquad
 \chi_R(x,\psi)=\chi\left(\frac{\psi-V_0(x)}{R}\right).
\]
Then $\D\chi_R=0$. For $R>2\|V_0\|_\infty+1$, $\chi_R=1$ on $0\le\psi\le R/2$ and $\chi_R=0$ for $\psi\ge3R$. Moreover $|\dpv\chi_R|\le C/R$.

\begin{lemma}\label{ceiling}
Under the hypotheses of Lemma~\ref{flux}, set $M=\|q(0,\cdot)\|_{L^\infty(\R_+)}$ and $Q(x)=(M^2+U^2(x)-U^2(0))^{1/2}$. Then $q(x,\psi)\le Q(x)$ on $\overline{\Omega_X}$.
\end{lemma}
\begin{proof}
We have $M\ge U(0)>0$, $Q\ge U$ and $Q'=F/Q$. Setting $f=q-Q$, we obtain
\[
 \D f-c\dpv A(p)=-\frac{Ff}{qQ},\qquad
 A(p)\dpv f=\frac{|p|^{n+1}}{2q}\ge0 .
\]
Using \eqref{chainformula} with $J_\delta$ from the proof of Lemma~\ref{local} and letting $\delta\downarrow0$ on compact subsets of $\Omega_X$ gives
\[
 \D f_+-c\dpv\big(\one_{\{f>0\}}A(p)\big)\le0 .
\]
Fix $0<b<t<X$. Since $q(x,0)=0<Q(x)$, both $f_+$ and the truncated flux vanish near the wall, uniformly on $[b,t]$. Thus we can test with $\chi_R$ on $b<x<t$. More precisely, we first insert smooth cut-offs near the wall and at $b,t$. The wall cut-off can be removed by the preceding observation, and continuity gives the traces at $b,t$. Compactly supported $C^1$ tests are admissible by approximation. We obtain
\[
 \left[\int_0^\infty\chi_R f_+\dpsi\right]_{x=b}^{x=t}
 \le \frac{C}{R}\iint_{B_R(t)}|p|^n\dx\dpsi .
\]
For fixed $R$ the inlet term tends to zero as $b\downarrow0$, since $q(0,\psi)\le M$. Lemma~\ref{flux} and Fatou's lemma now give $\int_0^\infty f_+(t,\psi)\dpsi=0$ as $R\to\infty$. Continuity yields the result, including $x=X$.
\end{proof}

\begin{proof}[Proof of Theorem~\ref{l1}]
By Lemma~\ref{ceiling}, $q_i\le Q_i$. Since the order of $Q_1,Q_2$ is fixed by that of $M_1,M_2$, we have $Q_*=(m^2+U^2-U^2(0))^{1/2}$. Define
\[
 \omega_+=Q_1+Q_*,\qquad \omega=Q_1+Q_2 .
\]
The subscript on $\omega_+$ indicates the estimate for the positive part. We have
\[
 \omega_+'=\frac{F\omega_+}{Q_1Q_*},\qquad
 \omega'=\frac{F\omega}{Q_1Q_2}.
\]
For $\rho=1,\omega_+$ or $\omega$ we write, suppressing $x$,
\[
 K_\rho(a_1,a_2)=\frac{\rho F}{a_1a_2}-\rho',\qquad a_1,a_2>0 .
\]

To avoid imposing a wall flux trace on a member of $\mathcal W_X$, we translate the second solution. For $\ell>0$, set
\begin{align*}
 &r_\ell(x,\psi)=q_2(x,\psi+\ell),\qquad f_\ell=q_1-r_\ell,\\
 &p_i=\dpv w_i,\qquad p_2^\ell(x,\psi)=p_2(x,\psi+\ell),\qquad
 B_\ell=A(p_1)-A(p_2^\ell).
\end{align*}
Since $F$ and $v_0$ are independent of $\psi$, \eqref{weak} gives
\begin{equation}\label{shifteq}
 \D f_\ell-c\dpv B_\ell=-F\frac{f_\ell}{q_1r_\ell}.
\end{equation}
Applying \eqref{chainformula} with $J_\delta$ as above, we have
\begin{align*}
 \D J_\delta(f_\ell)-c\dpv(\theta_\delta(f_\ell)B_\ell)
       +c\theta_\delta'(f_\ell)B_\ell\dpv f_\ell
 &=-\theta_\delta(f_\ell)F\frac{f_\ell}{q_1r_\ell}.
\end{align*}
On each compact subset of $\Omega_X$, the positivity of $q_1,r_\ell$ and the monotonicity of $A$ imply
\[
 B_\ell\dpv f_\ell
 =\frac{B_\ell(p_1-p_2^\ell)}{2q_1}
   -\frac{B_\ell p_2^\ell f_\ell}{2q_1r_\ell}
 \ge-C_{\loc}|f_\ell|.
\]
As in \eqref{Katoerror}, the negative part of $\theta_\delta'(f_\ell)B_\ell\dpv f_\ell$ tends to zero in $L^1_{\loc}$. Letting $\delta\downarrow0$ and multiplying by $\rho$ yields, in $\mathcal D'(\Omega_X)$,
\begin{equation}\label{posshift}
 \D\big(\rho(f_\ell)_+\big)-c\dpv\big(\rho\one_{\{f_\ell>0\}}B_\ell\big)
        +K_\rho(q_1,r_\ell)(f_\ell)_+\le0 .
\end{equation}
For $\rho=\omega_+$ we use that on $\{f_\ell>0\}$,
\[
 r_\ell<q_1\le Q_1,\qquad r_\ell\le Q_2,\qquad q_1r_\ell\le Q_1Q_* .
\]
Hence $K_{\omega_+}(q_1,r_\ell)(f_\ell)_+\ge0$. Only this product needs to be nonnegative. For $\rho=1,\omega$ the coefficient itself is nonnegative everywhere in $\Omega_X$.

For $0<b<t<X$, we have $\min_{b\le x\le t}q_2(x,\ell)>0$. Since $q_1(x,0)=0$, continuity gives $d_\ell>0$ such that
\begin{equation}\label{nbhd}
 f_\ell(x,\psi)<0,\qquad b\le x\le t,\quad0\le\psi\le d_\ell.
\end{equation}
Thus the wall term vanishes for fixed $\ell$. Testing \eqref{posshift} with $\chi_R$ as in Lemma~\ref{ceiling} gives
\begin{align}
 &\left[\rho(x)\int_0^\infty\chi_R(f_\ell)_+\dpsi\right]_{x=b}^{x=t}
   +\int_b^t\!\int_0^\infty\chi_R K_\rho(q_1,r_\ell)(f_\ell)_+\dpsi\dx\notag\\
 &\quad\le c\|\rho\|_\infty\int_b^t\!\int_0^\infty|\dpv\chi_R|
                   \big(|p_1|^n+|p_2^\ell|^n\big)\dpsi\dx .\label{move}
\end{align}
We first let $\ell\downarrow0$ with $R,b,t$ fixed. The section integrals converge by continuity, and Fatou's lemma applies to the nonnegative integral on the left. For the translated flux on the right, a change of variables gives
\begin{align*}
 &\int_b^t\!\int_0^\infty|\dpv\chi_R(x,\psi)|\,|p_2^\ell|^n\dpsi\dx\\
 &\quad=\int_b^t\!\int_\ell^\infty|\dpv\chi_R(x,\eta-\ell)|\,|p_2(x,\eta)|^n\dd\eta\dx\\
 &\quad\longrightarrow\int_b^t\!\int_0^\infty|\dpv\chi_R(x,\eta)|\,|p_2(x,\eta)|^n\dd\eta\dx .
\end{align*}
The convergence follows by dominated convergence on a fixed bounded strip. We next let $b\downarrow0$ at fixed $R$. In this order of limits no integrability of the translated inlet difference on the half-line is needed. Writing $z=q_1-q_2$, we obtain
\begin{align*}
 &\rho(t)\int_0^\infty\chi_R(t,\psi)z_+(t,\psi)\dpsi
       +\int_0^t\!\int_0^\infty\chi_R K_\rho(q_1,q_2)z_+\dpsi\dx\\
 &\qquad\le \rho(0)I_+(0)+\frac C R\iint_{B_R(t)}
                   \big(|p_1|^n+|p_2|^n\big)\dx\dpsi .
\end{align*}
By Lemma~\ref{flux}, the last term tends to zero as $R\to\infty$. Applying Fatou's lemma, we conclude that
\[
 \rho(t)I_+(t)+\int_0^t\!\int_0^\infty K_\rho(q_1,q_2)z_+\dpsi\dx
       \le\rho(0)I_+(0).
\]
Continuity and Fatou's lemma extend the estimate to $t=X$. Taking $\rho=\omega_+$ and dropping the nonnegative integral proves \eqref{contraction}. If $z(0,\cdot)\in L^1(\R_+)$, we take $\rho=\omega$ in both orders and add. Since this weight is symmetric, we obtain \eqref{bothcontraction} and hence uniqueness for equal inlets.

It remains to prove strictness. Denote by $(h,Q)$ either $(z_+,Q_*)$ or $(|z|,Q_2)$, and put
\[
 J(x)=\int_0^\infty h(x,\psi)\dpsi,\qquad \rho=Q_1+Q .
\]
Assume $0<J(0)<\infty$. Then $J(s)<\infty$ for every $s$ by the estimates just proved. In \eqref{move} we may also keep $b=s>0$ fixed, let $\ell\downarrow0$ and then let $R\to\infty$. Indeed, the integral at $s$ converges by dominated convergence after removal of the translation, and Lemma~\ref{flux} still controls the flux at infinity. For $h=|z|$ we again add the inequalities in both orders. Since $\rho'=F\rho/(Q_1Q)$, we obtain, for $0\le s<t\le X$,
\[
 \rho(t)J(t)+\int_s^t\!\int_0^\infty F\rho
 \left(\frac1{q_1q_2}-\frac1{Q_1Q}\right)h\dpsi\dx
 \le \rho(s)J(s).
\]
Here $s=0$ follows from the preceding argument and $t=X$ by Fatou's lemma. No matching condition at the intermediate section is used.

Suppose that $U(t)>U(0)$ and $\rho(t)J(t)=\rho(0)J(0)$. Then $J(s)>0$ for every $s<t$, whereas the nonnegative integrand above vanishes almost everywhere on $(0,t)\times\R_+$. By continuity it vanishes throughout this open set. Choose $0<s<t$ with $F(s)>0$. Wherever $h(s,\psi)>0$, we have
\[
 q_1\le Q_1,\qquad q_2\le Q,\qquad q_1q_2=Q_1Q .
\]
Indeed, in the one-sided case $q_2<q_1\le Q_1$ there. Hence $q_1=Q_1$ and $q_2=Q$ on this set. It follows that $h(s,\cdot)$ takes only the values $0$ and $|Q_1(s)-Q(s)|$. Since it is continuous and vanishes at the wall, it is identically zero. This contradicts $J(s)>0$.
\end{proof}

\subsection{Dissipation at the wall}

The translation in \eqref{shifteq} removes the wall flux before we pass to the limit. For physical weak solutions the flux has a trace, and comparing the two solutions at the same $\psi$ retains a boundary term. We give two forms of the resulting estimate. With $\rho=1$ we retain the full pressure term. With $\rho=\omega$ we use part of it to quantify the contraction. Indeed, the bounds of Lemma~\ref{ceiling} give
\[
 K_\omega(q_1,q_2)=F\omega\left(\frac1{q_1q_2}-\frac1{Q_1Q_2}\right)\ge0
\]
for either sign of $z$.

\begin{corollary}\label{disswall}
Let $(u_i,v_i)$ be physical weak solutions with the same $U,v_0,\nu,n$ and possibly different inlet profiles. Assume $F\ge0$ and let $z=q_1-q_2$, where $q_i=\sqrt{w_i}$ are the transformed velocities. Suppose that $z(0,\cdot)\in L^1(\R_+)$. Write $\Delta\tau_w=\tau_{w,1}-\tau_{w,2}$ and $\|z(t)\|_1=\int_0^\infty|z(t,\psi)|\dpsi$, using Remark~\ref{terminal} at $t=X$. For $0<t\le X$ we have
\begin{equation}\label{contractionwall}
 \|z(t)\|_1+\int_0^t|\Delta\tau_w|\dx
       +\int_0^t\!\int_0^\infty\frac{F|z|}{q_1q_2}\dpsi\dx
 \le\|z(0)\|_1 .
\end{equation}
Moreover, for $\omega=Q_1+Q_2$ as in the proof of Theorem~\ref{l1},
\begin{align}
 &\omega(t)\|z(t)\|_1+\int_0^t\omega(x)|\Delta\tau_w|\dx\notag\\
 &\quad+\int_0^t\!\int_0^\infty F\omega
      \left(\frac1{q_1q_2}-\frac1{Q_1Q_2}\right)|z|\dpsi\dx
 \le\omega(0)\|z(0)\|_1 .\label{weightedwall}
\end{align}
Neither solution is required to have a positive shear lower bound.
\end{corollary}
\begin{proof}
Fix $0<b<t<X_1<X$. Proposition~\ref{vmprop} gives $w_i\in\mathcal W_{X_1}$ with the inlet matching required in Lemma~\ref{flux}. Hence $q_i\le Q_i$ by Lemma~\ref{ceiling}. Put $B_*=\mathcal P(p_1)-\mathcal P(p_2)$. The two solutions have the same forcing, wall velocity and constitutive law. We can therefore repeat the local sign approximation leading to \eqref{kato} on compact subsets of $\Omega_{X_1}$. Keeping the pressure term on the left and multiplying by $\rho=1$ or $\omega$, we obtain
\[
 \D(\rho|z|)-\dpv\big(\rho\operatorname{sgn}(z)B_*\big)
       +K_\rho(q_1,q_2)|z|\le0 .
\]
Use the test function $\theta^\epsilon\chi_R$ on $b<x<t$, where $\theta^\epsilon$ is the wall cut-off in Section~\ref{stabsec}. Since $\D\chi_R=0$ and $\chi_R=1$ for $\psi\le R/2$, the wall contribution for small $\epsilon$ is
\[
 \int_b^t\!\int_0^\infty \rho(\theta^\epsilon)'
    \big(\operatorname{sgn}(z)B_*-v_0|z|\big)\dpsi\dx
 \longrightarrow \int_b^t\rho(x)|\Delta\tau_w(x)|\dx .
\]
Indeed, \eqref{walllimit} uses only the physical traces, the zero wall values and the strict monotonicity of the common flux law. In particular $B_*(x,0)=\Delta\tau_w(x)$ for almost every $x$. Set $I_R(x)=\int_0^\infty\chi_R(x,\psi)|z(x,\psi)|\dpsi$. By Fatou's lemma for the nonnegative term involving $K_\rho$, letting $\epsilon\downarrow0$ yields
\begin{align*}
 &\rho(t)I_R(t)+\int_b^t\rho|\Delta\tau_w|\dx
     +\int_b^t\!\int_0^\infty\chi_R K_\rho(q_1,q_2)|z|\dpsi\dx\\
 &\qquad\le \rho(b)I_R(b)+\frac CR\iint_{B_R(t)}
                  \big(|p_1|^n+|p_2|^n\big)\dx\dpsi .
\end{align*}
No prior integrability of the pressure term at the wall is needed. For fixed $R$ we have $I_R(b)\to I_R(0)$ as $b\downarrow0$ by continuity. Then let $R\to\infty$, using Lemma~\ref{flux}, dominated convergence at the inlet and Fatou's lemma on the left. This gives \eqref{contractionwall} for $\rho=1$ and \eqref{weightedwall} for $\rho=\omega$. Finally let $t\uparrow X$, as justified below.
\end{proof}

\begin{remark}\label{terminal}
For clarity we justify the last passage even if the terminal velocity vanishes on an interval. Fix $\psi\ge0$ and let $x\uparrow X$. By uniform matching to a positive outer velocity, $Y(x,\psi)$ stays bounded. By continuity every limit point belongs to the level set
\[
 \{y\ge0:\Psi(X,y)=\psi\}.
\]
This is a nonempty compact interval since $\Psi(X,\cdot)$ is continuous, nondecreasing and unbounded. If it has positive length, $u(X,\cdot)=\partial_y\Psi(X,\cdot)$ vanishes throughout it. Hence $q(X,\psi)=u(X,y_*)$ is independent of the choice of $y_*$ in the level set. This proves convergence even when $\psi$ varies and tends to a finite limit. In particular, $w=q^2$ extends continuously to the terminal section. Since $\|\dpv w\|_\infty\le2\|\partial_yu\|_\infty$ on every shorter interval by Proposition~\ref{vmprop}, the extension belongs to $\mathcal W_X$. Fatou's lemma therefore applies at the terminal section in \eqref{contractionwall} and \eqref{weightedwall}.
\end{remark}

\begin{example}\label{slowdecay}
Take $U(x)=1+x$, $v_0=0$ and let $u_0$ be the increasing profile in Example~\ref{example} with $\eta=1$. Choose $\phi\in C_c^\infty(0,1)$ symmetric about $1/2$, with $\phi(1/2)=1$, and put
\[
 \zeta(s)=(1/2-s)\phi(s),\qquad
 u_{0,1}(y)=u_0(y),\qquad u_{0,2}(y)=u_0(y)+R^{-1}\zeta(y-R).
\]
For $R$ large, $0<u_{0,i}(y)\le1$ for $y>0$. Indeed, on $[R,R+1]$ the defect $1-u_0(y)=(1+y)^{-1/2}$ dominates $R^{-1}\|\zeta\|_\infty$. Yet $u_{0,2}'(R+1/2)<0$ since $\zeta'(1/2)=-1$. Both inlets satisfy {\rm(H)}, so the existence result in \cite[Theorem~8.4.13]{OS} and Theorem~\ref{main} apply on every finite interval.

Although neither physical inlet defect belongs to $L^2(\R_+)$, the transformed inlet difference has compact support. In fact $\int_0^1\zeta(s)\dd s=0$, so the two inlet stream functions agree for $y\le R$ and $y\ge R+1$. Here $M_1=M_2=1$ and $Q_1=Q_2=1+x$. Dropping the nonnegative last integral in \eqref{weightedwall} gives
\[
 (1+t)\|z(t)\|_1+\int_0^t(1+x)|\Delta\tau_w(x)|\dx
       \le\|z(0)\|_1 .
\]
For each fixed inlet, uniqueness implies that the solutions on different finite intervals agree on their overlap. Thus, for these slowly decaying inlet defects and a nonmonotone second inlet,
\[
 \|q_1(t,\cdot)-q_2(t,\cdot)\|_{L^1(\R_+)}=O((1+t)^{-1})
 \qquad\text{as }t\to\infty .
\]
Monotone convergence also gives
\[
 \int_0^\infty(1+x)|\Delta\tau_w(x)|\dx\le\|z(0)\|_1 .
\]
\end{example}

\subsection{Optimality of the contraction factors}\label{optrates}

We first show that if an inlet is constant on a sufficiently long interval in $\psi$, then in the middle of this interval the solution is determined by an ordinary differential equation. We shall use this fact both to approximate the optimal factors and to decide whether they are attained.

\begin{lemma}\label{constantinterval}
Let $w,M,Q$ be as in Lemma~\ref{ceiling} and fix $B\ge Q^2(X)$. Suppose that $q(0,\psi)=b>0$ for $d\le\psi\le d+L$, where $d>0$. Put
\[
 P_b(x)=\sqrt{b^2+U^2(x)-U^2(0)} .
\]
There exists $S>0$, depending only on $n,\nu,B$ and $\|v_0\|_\infty$, such that, if $L>2(1+SX)$, then
\[
 q(x,\psi)=P_b(x),\qquad
 0\le x\le X,\quad d+1+Sx\le\psi\le d+L-1-Sx .
\]
\end{lemma}
\begin{proof}
By Lemma~\ref{ceiling} and $b\le M$, both $q^2$ and $P_b^2$ are bounded by $B$. Put $k=2+1/(n-1)$ and choose $D>0$ so that
\[
 H(r)=D\int_0^r \big((s(1-s))_+\big)^k\dd s,\qquad H(1)=2B .
\]
Then $H\in C^2(\R)$, $H=0$ for $r\le0$ and $H=2B$ for $r\ge1$. Also $|(A(H'))'|\le K H'$ with $K$ depending only on $n,B$, since on $0<r<1$,
\[
 \frac{(A(H'))'}{H'}=nkD^{n-1}[r(1-r)]^{k(n-1)-1}(1-2r).
\]
Take $S=1+\|v_0\|_\infty+2c\sqrt{3B}\,K$ and put
\begin{align*}
 &r_1=d+1+Sx-\psi,\qquad r_2=\psi-d-L+1+Sx,\\
 &b^\pm=P_b^2\pm\big(H(r_1)+H(r_2)\big).
\end{align*}
Since $L>2(1+SX)$, at most one of $r_1,r_2$ is positive. On $\{r_j>0\}$ we have $\dpv A(\dpv b^\pm)=\pm(A(H'))'(r_j)$ by the oddness of $A$. Using $(P_b^2)'=2F$ we obtain, wherever $b^\pm>0$ in this set,
\begin{align*}
 \pm\big(\D b^\pm-2c\sqrt{b^\pm}\,\dpv A(\dpv b^\pm)-2F\big)
 &\ge \big(S-|v_0|-2c\sqrt{3B}\,K\big)H'(r_j)\ge0 .
\end{align*}
If $r_1,r_2\le0$, the left hand side vanishes.

On the rectangle $[0,t]\times[d,d+L]$, $t<X$, we have $b^-\le w\le b^+$ at $x=0$ and $b^-<0\le w<b^+$ on both lateral sides. Thus $b^-\le w$ by Lemma~\ref{local}. For the upper bound, put $l=\sqrt{b^+}$, $f=q-l$ and $B_1=A(p)-A(\dpv b^+)$. Then
\[
 \D f-c\dpv B_1=F(1/q-1/l)-g,\qquad
 g=\D l-c\dpv A(\dpv b^+)-F/l\ge0.
\]
The right hand side is nonpositive on $\{f>0\}$. Moreover,
\[
 B_1\dpv f
 =\frac{B_1(p-\dpv b^+)}{2q}-\frac{B_1\dpv b^+}{2ql}f
 \ge -C|f|
\]
on this rectangle, since $q$ and $l$ are bounded away from zero there. Take $\theta_\delta$ and $J_\delta$ as in Lemma~\ref{local}. By \eqref{chainformula} and \eqref{approx}, we have in distributions
\[
 \D J_\delta(f)-c\dpv\big(\theta_\delta(f)B_1\big)
 \le -c\theta_\delta'(f)B_1\dpv f
 \le C\one_{\{\delta<f<2\delta\}} .
\]
Here $C$ is independent of $\delta$. The last bound tends to zero in $L^1$ on the fixed rectangle by dominated convergence, including on $\{f=0\}$ where the indicator vanishes for every $\delta>0$. Since $f<0$ near both lateral sides, $J_\delta(f)$ and $\theta_\delta(f)B_1$ vanish there. Integrating as in \eqref{localid}--\eqref{localgr} between $0<s<x<t$ and letting $\delta\downarrow0$, we obtain
\[
 \int_d^{d+L}f_+(x,\psi)\dpsi
 \le\int_d^{d+L}f_+(s,\psi)\dpsi
 \longrightarrow 0\qquad\text{as }s\downarrow0
\]
by continuity and the inlet inequality. Hence $f_+=0$ and $b^-\le w\le b^+$ on the rectangle. The two bounds agree where $r_1,r_2\le0$. Taking $t\uparrow X$ gives the assertion at $X$ by continuity.
\end{proof}

\begin{proposition}\label{sharpfactors}
Fix $X>0$, $\nu>0$, $n>1$ and $U,v_0$ satisfying {\rm H1} and \eqref{global} on $[0,X]$. Prescribe $M_1,M_2\ge U(0)$. Let $\mathcal C(M_1,M_2)$ consist of the pairs of physical weak solutions with these common data whose inlets satisfy {\rm H2}--{\rm H3} and $\|u_{0,i}\|_\infty=M_i$, $i=1,2$. With the notation of Theorem~\ref{l1} and Remark~\ref{terminal}, for each $0\le t\le X$ we have
\begin{align}
 \sup_{\mathcal C(M_1,M_2)}\frac{I_+(t)}{I_+(0)}
   &=\frac{M_1+m}{Q_1(t)+Q_*(t)},\label{optimalpositive}\\
 \sup_{\mathcal C(M_1,M_2)}\frac{\|z(t)\|_1}{\|z(0)\|_1}
   &=\frac{M_1+M_2}{Q_1(t)+Q_2(t)}.\label{optimalabsolute}
\end{align}
Each supremum is taken over pairs with finite, positive denominator. Both values are unchanged if the inlets must equal $U(0)$ for all sufficiently large $y$.
\end{proposition}

\begin{proof}
The inlet transformation preserves the supremum of each velocity. Thus Theorem~\ref{l1} and Remark~\ref{terminal} give the upper bounds for $0\le t\le X$. For the lower bounds we take inlets that are constant on a common interval of length $L$ in $\psi$. Lemma~\ref{constantinterval} gives the exact values of both solutions on a shorter interval.

\smallskip
\noindent\textit{Step 1. Construction of the inlets.}
Set $b_1=M_1$, $b_2=a$, where
\begin{equation}\label{plateauvalues}
 a=
 \begin{cases}
 M_2,& M_1>M_2,\\
 M_1-\delta,& M_1\le M_2,
 \end{cases}
 \qquad 0<\delta<U(0)/2 .
\end{equation}
Thus $U(0)/2\le a<M_1$ and $a\le M_2$. To satisfy the compatibility condition choose $g(0)>0$ and solve, for small $y\ge0$,
\[
 \nu n g^{n-1}g'=v_0(0)g-F(0),\qquad
 u_*(y)=\int_0^y g(s)\dd s .
\]
The solution is smooth with $g>0$ on a short interval. There the left hand side of \eqref{compatibility} vanishes identically for $u_*$. Write $\Psi_*(y)=\int_0^y u_*(s)\dd s$ and $q_*(\Psi_*(y))=u_*(y)$. Fix $d>0$ so small that $q_*$ is defined on $[0,d]$ and $0<q_*<U(0)/4$ on $(0,d]$.

For $L>2$ construct $q_{0,i}$ as follows. On $[0,d/2]$ take $q_{0,i}=q_*$. On $[d/2,d]$ join $q_*$ to $b_i$ by a smooth convex combination which agrees with the respective functions near the endpoints. Put
\[
 q_{0,i}(\psi)=b_i\qquad(d\le\psi\le d+L).
\]
On the next three unit intervals join $b_i$ to $M_i$, keep the value $M_i$, and join it to $U(0)$, respectively. Use smooth cut-offs constant near the endpoints, and set $q_{0,i}=U(0)$ thereafter. Then $0<q_{0,i}\le M_i$ on $\R_+$ and the supremum is $M_i$ even when $a<M_2$.

Define $Y_{0,i}(\psi)=\int_0^\psi q_{0,i}(s)^{-1}\dd s$ and $u_{0,i}(Y_{0,i}(\psi))=q_{0,i}(\psi)$. Since $q_*(\psi)/\sqrt\psi\to\sqrt{2g(0)}$ as $\psi\downarrow0$, $Y_{0,i}$ is finite and agrees there with $\Psi_*^{-1}$. It is strictly increasing onto $[0,\infty)$. The resulting inlets coincide with $u_*$ near zero, are smooth for positive heights and are eventually constant. Hence {\rm H2}--{\rm H3} hold. By the existence part of \cite[Theorem~8.4.13]{OS} and \eqref{global}, the two solutions exist on the same prescribed interval $[0,X]$ for every $L$. Their transformed inlet data are $q_i(0,\cdot)=q_{0,i}$. The transition regions have bounded length, so
\begin{equation}\label{plateauinlet}
 I_+(0)=L(M_1-a)+O(1),\qquad
 \|z(0)\|_1=L(M_1-a)+O(1).
\end{equation}

\smallskip
\noindent\textit{Step 2. Passage to the supremum.}
Apply Lemma~\ref{constantinterval} with $B=\max_i Q_i^2(X)$ and put $R=1+SX$. In particular, $R$ is independent of $L$ and $\delta$. For $L>2R$ we have
\begin{equation}\label{plateau}
 q_1(x,\psi)=Q_1(x),\qquad q_2(x,\psi)=P_a(x),\qquad
 d+R\le\psi\le d+L-R
\end{equation}
for $0\le x\le X$. Since $M_1>a$, it follows that
\[
 I_+(t)\ge (L-2R)(Q_1(t)-P_a(t)).
\]
For fixed $a<M_1$ we divide by $I_+(0)$ and let $L\to\infty$. By \eqref{plateauinlet},
\[
 \liminf_{L\to\infty}\frac{I_+(t)}{I_+(0)}
 \ge\frac{Q_1(t)-P_a(t)}{M_1-a}
 =\frac{M_1+a}{Q_1(t)+P_a(t)} .
\]
For $M_1>M_2$ we have $a=m$. For $M_1\le M_2$ we now let $\delta\downarrow0$, so that $a\uparrow m=M_1$. This proves \eqref{optimalpositive}. For \eqref{optimalabsolute}, interchange the indices if necessary so that $M_1\ge M_2$. Use $\|z(t)\|_1\ge I_+(t)$ and the second formula in \eqref{plateauinlet}. Since $m=M_2$ in this ordering, the same limits give exactly the factor in \eqref{optimalabsolute}. All the constructed inlets equal $U(0)$ beyond a finite height, which may increase with $L$.
\end{proof}

\subsection{Attainment of the optimal factors}\label{attainsec}

\begin{proposition}\label{attainment}
Under the hypotheses of Proposition~\ref{sharpfactors}, fix $0<t\le X$. If $U(t)>U(0)$, neither supremum in \eqref{optimalpositive}--\eqref{optimalabsolute} is attained. If $U(t)=U(0)$, a single pair in $\mathcal C(M_1,M_2)$ attains both suprema. The two inlets can be chosen equal to $U(0)$ for all sufficiently large $y$.
\end{proposition}
\begin{proof}
By Remark~\ref{terminal}, both transformed solutions belong to $\mathcal W_X$, including at the terminal section. If $U(t)>U(0)$, the strict inequalities in Theorem~\ref{l1} therefore apply also when $t=X$. Since the denominators in \eqref{optimalpositive}--\eqref{optimalabsolute} are finite and positive, neither ratio can attain its supremum.

Suppose now that $U(t)=U(0)$. Since $F\ge0$, we have $U=U_0:=U(0)$ and $F=0$ on $[0,t]$. Both factors are one. We shall separate the positive and negative parts of the inlet difference by an interval on which the two velocities remain equal to $U_0$.

Take $B=\max_i Q_i^2(X)$ and $S$ as in Lemma~\ref{constantinterval}. As in Step~1 of the proof of Proposition~\ref{sharpfactors}, use the same profile $q_*$ near zero for both inlets and join it smoothly to $U_0$ from below. In the constant tail choose five successive intervals of lengths $L,1,L,1,L$, where $L>2(1+SX)$. Let $\phi_1,\phi_2$ be nonnegative smooth functions compactly supported in the second and fourth intervals, respectively, each with maximum one. For $0<\delta<U_0/2$, prescribe the inlet velocities on the tail by
\[
 q_{0,1}=U_0+(M_1-U_0)\phi_1-\delta\phi_2 ,\qquad
 q_{0,2}=U_0-\delta\phi_1+(M_2-U_0)\phi_2 .
\]
On the tail, $U_0-\delta\le q_{0,i}\le M_i$, and each $q_{0,i}$ attains $M_i$. As in Step~1 above, inversion gives physical inlets satisfying {\rm H2}--{\rm H3}. By \cite[Theorem~8.4.13]{OS} and \eqref{global}, they give a pair in $\mathcal C(M_1,M_2)$. Since
\[
 z(0,\cdot)=(M_1-U_0+\delta)\phi_1-(M_2-U_0+\delta)\phi_2 ,
\]
both parts have positive mass even when $M_1=M_2=U_0$.

Remove a length $1+SX$ from each end of the first, third and fifth intervals. On the three remaining subintervals, Lemma~\ref{constantinterval} with $b=U_0$ gives $q_1=q_2=U_0$ for $0\le x\le t$. Choose $\eta_i\in C_c^\infty(\R_+)$, $0\le\eta_i\le1$, $i=1,2$, with disjoint supports, such that $\eta_i=1$ on $\operatorname{supp}\phi_i$ and $\eta_i'$ is supported in the interiors of these subintervals. Indeed, the length of each remaining interval is $L-2(1+SX)>0$. Place the decreasing transition of $\eta_1$ in the left half of the middle interval and the increasing transition of $\eta_2$ in its right half, leaving a gap between their supports. On the supports of $\eta_i'$ we have $z=0$ and $p_1=p_2=0$ almost everywhere. Testing the difference of the two equations in \eqref{weak} with $\zeta(x)\eta_i(\psi)$, $\zeta\in C_c^\infty(0,t)$, we obtain in $\mathcal D'(0,t)$
\begin{equation}\label{masslocal}
 \frac{d}{dx}\int_0^\infty\eta_i z\dpsi
 =\int_0^\infty\eta_i'\big(v_0z-c[A(p_1)-A(p_2)]\big)\dpsi=0.
\end{equation}
The integrals on the left of \eqref{masslocal} are continuous up to both endpoints by compact support and Remark~\ref{terminal}. Consequently,
\begin{align*}
 I_+(0)&=\int_0^\infty\eta_1 z(t,\psi)\dpsi\le I_+(t),\\
 \|z(0)\|_1&=\int_0^\infty(\eta_1-\eta_2)z(t,\psi)\dpsi\le\|z(t)\|_1 .
\end{align*}
The upper bounds in Proposition~\ref{sharpfactors} give the reverse inequalities since both factors equal one. This proves the proposition.
\end{proof}

\bigskip
\noindent\textbf{Acknowledgements.}\enspace
Zhonger Wu is supported by National Natural Science Foundation of China Grant 12601431 and STU Scientific Research Initiation Grant NTF25028T.

\medskip
\noindent\textbf{Data availability.}\enspace
No datasets were generated or analyzed in this work.

\medskip
\noindent\textbf{Disclosure on AI Use.}\enspace
OpenAI's ChatGPT was used for literature searches, to develop and check mathematical arguments, and to draft and revise the manuscript. The author assumes responsibility for all content.

\begingroup
\fontsize{9.65}{11.35}\selectfont

\endgroup
\end{document}